\documentclass[11pt,a4paper,reqno]{amsart}
\usepackage{amsmath,amssymb,mathrsfs}
\usepackage[margin=28mm]{geometry}
\usepackage{xcolor}
\definecolor{citationblue}{RGB}{0,0,255}
\definecolor{crossrefred}{RGB}{171,32,43}
\usepackage[colorlinks=true,citecolor=citationblue,linkcolor=crossrefred,urlcolor=black]{hyperref}
\makeatletter
\g@addto@macro\@citestyle{\color{citationblue}}
\makeatother
\numberwithin{equation}{section}
\newtheorem{theorem}{Theorem}[section]
\newtheorem{lemma}[theorem]{Lemma}
\newtheorem{proposition}[theorem]{Proposition}

\theoremstyle{remark}
\newtheorem{remark}[theorem]{Remark}
\theoremstyle{definition}
\newtheorem{problem}[theorem]{Problem}

\newcommand{\R}{\mathbb R}
\newcommand{\B}{\mathbb B}
\newcommand{\Sp}{\mathbb S}
\newcommand{\Id}{\mathrm{Id}}
\newcommand{\grad}{\operatorname{grad}^{\Sigma}}
\newcommand{\Div}{\operatorname{div}^{\Sigma}}
\newcommand{\Delt}{\Delta^{\Sigma}}
\newcommand{\Ds}{D^{\Sigma}}
\newcommand{\Dt}{D^{\widetilde\Sigma}}
\newcommand{\gs}{\gamma^{\Sigma}}
\newcommand{\gt}{\gamma^{\widetilde\Sigma}}
\newcommand{\ns}{\nabla^{\Sigma}}
\newcommand{\nt}{\nabla^{\widetilde\Sigma}}
\newcommand{\dd}{\,dA}
\newcommand{\ds}{\,ds}
\newcommand{\ip}[2]{\langle #1,#2\rangle}
\newcommand{\re}{\operatorname{Re}}
\DeclareMathOperator{\tr}{tr}

\title[Free boundary minimal annuli]{A spinorial proof of rigidity\\
for free boundary minimal annuli}

\author[Y. H. Zhao]{Yuhang Zhao}
\address{School of Mathematics and Statistics, Hainan University, Haikou, China}
\email{yuhangzhao@hainanu.edu.cn}
\thanks{Y. H. Zhao is supported by a start-up grant from Hainan University (No. XJ2600004145).}

\date{}
\hypersetup{pdftitle={A spinorial proof of rigidity for free boundary minimal annuli},
  pdfauthor={Yuhang Zhao},
  pdfsubject={Free boundary minimal annuli in the Euclidean unit ball}}

\begin{document}
\begin{abstract}
Chodosh and \mbox{Gianocca}~\cite{CG} and Parise and Zhu~\cite{PZ}
recently gave independent proofs of the Fraser--Li conjecture that
every embedded free boundary minimal annulus in the \mbox{Euclidean} unit
three-ball is congruent to the critical catenoid.
We give a new proof using the Dirac operator for the metric
induced by the Gauss map.
For free boundary minimal immersions of compact connected oriented
surfaces of arbitrary genus in the same ball, we introduce a
Dirichlet-to-Neumann operator for the Dirac energy under the MIT
boundary condition. If its first eigenvalue is $1$, then the first
positive Steklov eigenvalue is $1$ and the coordinate functions
span the corresponding eigenspace.
\end{abstract}
\maketitle
\vspace{-11pt}
\raggedbottom
\linespread{1.03}\selectfont
\setlength{\jot}{4.25pt}
\setlength{\abovedisplayskip}{6.75pt plus 2pt minus 1.5pt}
\setlength{\belowdisplayskip}{\abovedisplayskip}
\setlength{\abovedisplayshortskip}{2.75pt plus 1.5pt minus 1pt}
\setlength{\belowdisplayshortskip}{4.25pt plus 1.5pt minus 1pt}
\setlength{\parskip}{0.5pt plus 0.5pt}
\makeatletter
\def\@textbottom{\vskip 0pt plus 21pt}
\makeatother
\clubpenalty=5000
\widowpenalty=5000

\section{Introduction and main results}\label{sec:introduction}

Nitsche~\cite{Nit} proved that every free boundary minimal disk in
the Euclidean unit ball $\B^3\subset\R^3$ is an equatorial disk.
Fraser and Li~\cite[Conjecture~1.1]{FL} conjectured that the
critical catenoid is the only embedded free boundary minimal annulus
in $\B^3$ up to congruence. This is the free boundary
analogue of the Lawson conjecture for embedded minimal tori in $S^3$,
proved by Brendle~\cite{Bre}.

The coordinate functions of a free boundary minimal immersion in
$\B^3$ satisfy the Steklov equations with eigenvalue $1$~\cite{FS11}.
Fraser and Schoen~\cite[Theorem~1.2]{FS} proved that a free boundary
minimal annulus immersed by first Steklov eigenfunctions is congruent
to the critical catenoid. It therefore suffices to show that the first
positive Steklov eigenvalue $\sigma_1$ of an embedded annulus is $1$.
For earlier results under symmetry assumptions, see McGrath~\cite{McG},
Kusner and McGrath~\cite{KM}, and Seo~\cite{Seo26}.

Recently, Chodosh and Gianocca~\cite[Theorem~1.1 and Corollary~1.2]{CG}
proved that \mbox{$\sigma_1=1$} for every compact connected embedded free
boundary minimal surface of genus zero in $\B^3$, settling the
Fraser--Li conjecture for annuli. Independently, Parise and
Zhu \mbox{\cite[Theorems~1.1 and~1.3]{PZ}} proved the conjecture by showing
that the coordinate functions span the first Steklov eigenspace of
every such annulus.

Both proofs use the radial graph property of an embedded annulus
$\Sigma$, which Kusner and McGrath~\cite{KM} deduced from the two-piece
property of Lima and Menezes~\cite{LM}. In each proof the key step
is to show that the quadratic form
\[
 Q(f)=\int_\Sigma|\grad f|^2\dd-\int_{\partial\Sigma}f^2\ds,
 \qquad f\in H^1(\Sigma),
\]
has index one. Here $dA$ and $ds$ are the area and boundary length
elements. Since $Q(1)<0$ and $1$ is $Q$-orthogonal to functions of
zero boundary mean, index one gives $\sigma_1\geq1$. The coordinates
give equality.

Chodosh and Gianocca~\cite[Lemmas~3.4--3.5 and Theorem~3.6]{CG}
use radial projection to bound the index of $Q$ by that of a
quadratic form on $S^2$ associated with a nonnegative divergence-free
tensor. They then prove that the latter form has index one.

\goodbreak
\begin{samepage}
In coordinates adapted to the flux axis, Parise and
Zhu~\cite[Propositions~3.4, 4.2, and~5.1]{PZ} transform $Q$
into a Neumann quadratic form on a cylinder. They use a kernel
function with positive longitudinal derivative in the interior
to show that this form has index one and nullity three
\cite[Proposition~5.3 and Theorem~6.3]{PZ}.
\end{samepage}

Our approach is inspired by our recent spinorial proof
of the Lawson conjecture~\cite{ZhaoLawson}. Here the Gauss map
plays the role of the polar immersion. Unlike the two proofs
above, ours does not rely on the fact that the annulus avoids
the origin. A sharp Dirac estimate for the metric induced by
the Gauss map leads to a new proof of the following theorem.
\par\nobreak
\begin{theorem}[Critical catenoid conjecture]\label{thm:main}
Every embedded free boundary minimal \mbox{annulus} in $\B^3$ is
congruent to the critical catenoid.
\end{theorem}

Our second result concerns the first Steklov eigenspace.
For embedded free boundary minimal surfaces of any genus in $\B^3$,
Fraser and Li~\cite[Corollary~3.2 and Conjecture~3.3]{FL} proved
$\sigma_1\geq\frac{1}{2}$ and conjectured $\sigma_1=1$.
When $\sigma_1=1$, do the coordinate functions span the first
eigenspace? In genus zero, the answer is affirmative.
The disk case is classical. Otherwise, the three coordinate
functions are linearly independent and hence form a basis by
the multiplicity bound of Fraser and
Schoen~\cite[Theorem~2.3]{FS}.

For a closed connected oriented surface minimally immersed in $S^3$,
we proved that if the lowest
eigenvalue of the square of the induced Dirac operator is $1$, then
the first positive Laplace eigenvalue is $2$ and the coordinate
functions span its eigenspace~\mbox{\cite[Theorem~1.2]{ZhaoLawson}}.

To adapt this variational argument to surfaces with boundary,
we seek a Dirichlet-to-Neumann operator for the Dirac energy.
The Steklov variational principle suggests dividing the Dirac
energy by the squared $L^2$ norm of the boundary trace.

In defining their Dirichlet-to-Neumann operator on differential forms,
Raulot and Savo \mbox{\cite[Sec.~1.1]{RSDN}} prescribe the tangential
trace of the harmonic extension $\widehat\omega$ and impose
$\iota_\nu\widehat\omega=0$, where $\nu$ is a unit normal to the boundary.
By analogy, we prescribe one MIT component of the spinor trace
and set the other to zero.

Let $F\colon\Sigma\to\overline{\B^3}$ be a free boundary minimal
immersion of a compact connected oriented surface with nonempty
boundary. Write $\Sp\Sigma$, $\gs$, and $\Ds$ for the induced spinor
bundle, Clifford action, and Dirac operator. With $\nu$ the outward
unit conormal, the MIT projections on $\Sp\Sigma|_{\partial\Sigma}$ are
\begin{equation}\label{eq:MIT}
 P_\pm=\frac{1}{2}(\Id\pm i\gs(\nu)).
\end{equation}
For any $\eta\in C^\infty(\Sp\Sigma|_{\partial\Sigma})$, let $\varphi_\eta$ solve
\begin{equation}\label{eq:Dirac-Dirichlet}
 (\Ds)^2\varphi_\eta=0\quad\text{in }\Sigma,\qquad
 \varphi_\eta=\eta\quad\text{on }\partial\Sigma.
\end{equation}
For $P_+\eta=0$, we define the Dirichlet-to-Neumann operator for the Dirac energy by
\begin{equation}\label{eq:Dirac-DN}
 \mathcal T^\Sigma\eta=-iP_-\Ds\varphi_\eta
 \quad\text{on }\partial\Sigma.
\end{equation}
Its first eigenvalue is
\begin{equation}\label{eq:intro-Dirac-DN}
 \lambda_1(\mathcal T^\Sigma)
 =\inf_{\substack{\varphi\in H^1(\Sp\Sigma),\ P_+\varphi=0\\
                  \varphi|_{\partial\Sigma}\not\equiv0}}
   \frac{\int_\Sigma|\Ds\varphi|^2\dd}
        {\int_{\partial\Sigma}|\varphi|^2\ds}.
\end{equation}
Appendix~\ref{app:Dirac-DN} discusses the spectral properties of
$\mathcal T^\Sigma$ and proves \eqref{eq:intro-Dirac-DN}.
Lemma~\ref{lem:parallel-spinors} shows that $1$ is an eigenvalue,
so $\lambda_1(\mathcal T^\Sigma)\leq1$.
When equality holds, we obtain the following characterization
of the first Steklov eigenspace.

\enlargethispage{\baselineskip}
\begin{theorem}[The first Steklov eigenspace]\label{thm:MIT-to-Steklov}
Let $F\colon\Sigma\to\overline{\B^3}$ be a smooth free boundary
minimal immersion of a compact connected oriented surface with
nonempty boundary. If $\lambda_1(\mathcal T^\Sigma)=1$, then
$\sigma_1(\Sigma)=1$ and
\begin{equation}\label{eq:first-eigenspace}
 \bigl\{f\in C^\infty(\Sigma,\R)\mid
        \Delt f=0\text{ in }\Sigma,\ \partial_\nu f=f\text{ on }\partial\Sigma\bigr\}
 =\bigl\{\ip{F}{c}\mid c\in\R^3\bigr\}.
\end{equation}
This space has real dimension two if $F$ is totally geodesic
and three otherwise.
\end{theorem}

\goodbreak
This raises the following question for embedded surfaces of genus zero.

\begin{problem}\label{prob:genus-zero}
Let $\Sigma$ be a compact connected oriented surface of genus zero
with $r\geq1$ boundary components, and let
$F\colon\Sigma\hookrightarrow\overline{\B^3}$ be a free boundary
minimal embedding. Is $\lambda_1(\mathcal T^\Sigma)=1$ for the induced
spin structure and the MIT boundary condition $P_+\varphi=0$?
\end{problem}

By Theorem~\ref{thm:MIT-to-Steklov}, an affirmative answer would
give a spinorial proof of the theorem of Chodosh and
Gianocca~\cite[Theorem~1.1]{CG}.

\begin{remark}\label{rem:disk-catenoid}
For $r=1$, Nitsche's theorem~\cite{Nit} implies that $F$
maps $\Sigma$ isometrically onto an equatorial disk.
Let $\psi$ be a smooth harmonic spinor, so $\Ds\psi=0$.
By the Schr\"odinger--Lichnerowicz formula~\eqref{eq:Lichnerowicz}
with $k=0$, we have
\[
 (\ns)^*\ns\psi=(\Ds)^2\psi=0,\qquad
 \Delt|\psi|^2=-2|\ns\psi|^2.
\]
Green's identity for $1-|F|^2$ and $|\psi|^2$ then gives
\[
 \int_{\partial\Sigma}|\psi|^2\ds-2\int_\Sigma|\psi|^2\dd
 =\int_\Sigma(1-|F|^2)|\ns\psi|^2\dd\geq0.
\]
Parallel spinors give equality, so $\lambda_1(\mathcal T^\Sigma)=1$
by Lemma~\ref{lem:DN-harmonic-characterization}. For $r=2$ this follows
from Fraser and Li~\cite[Corollary~3.2]{FL} and Proposition~\ref{prop:MIT}.
The question remains for $r\geq3$.
\end{remark}

\begin{remark}\label{rem:immersed-annuli}
The embeddedness assumption in Problem~\ref{prob:genus-zero} is essential.
Fern\'andez, Hauswirth, and \mbox{Mira} \mbox{\cite[Theorem~1.1]{FHM}} and
Kapouleas and McGrath \mbox{\cite[Corollary~8.10]{KMcG}} independently
constructed nonrotational immersed free boundary minimal annuli
in $\B^3$. By \eqref{eq:annulus-implications} below and the rigidity
theorem of Fraser and Schoen~\cite[Theorem~1.2]{FS}, the critical
catenoid is, up to congruence, the only immersed annulus with
$\sigma_1\geq\frac{1}{2}$. All other immersed annuli satisfy
$\sigma_1<\frac{1}{2}$ and, by Theorem~\ref{thm:MIT-to-Steklov}
and Lemma~\ref{lem:parallel-spinors}, $\lambda_1(\mathcal T^\Sigma)<1$.
\end{remark}

\subsection*{Outline of the proof}

Let $F\colon\Sigma\to\overline{\B^3}$ be a free boundary minimal
immersion of an annulus with induced metric $g^\Sigma$.
Choose the orientation as in Lemma~\ref{lem:Hopf}. The Gauss map $N$
is an immersion with metric $k^2g^\Sigma$, where $k$ is the positive
principal curvature of $F$. Let $\widetilde\Sigma$ be the annulus
with the metric, orientation, and spin structure induced from $S^2$
by $N$, and let $\Dt$ be its Dirac operator. We prove the implications
\begin{equation}\label{eq:annulus-implications}
 \sigma_1\geq\frac{1}{2}
 \;\xrightarrow{\ \text{Proposition~\ref{prop:MIT}}\ }\;
 \lambda_1(\mathcal T^\Sigma)=1
 \;\xrightarrow{\ \text{Theorem~\ref{thm:MIT-to-Steklov}}\ }\;
 \sigma_1=1.
\end{equation}
Embeddedness enters only through the bound $\sigma_1\geq\frac{1}{2}$
of Fraser and Li~\cite[Corollary~3.2]{FL}. The strict inequality
of Batista and Cunha~\cite{BC} is not needed.

For the first implication, Euclidean parallel transport from $F$
to $N$ gives a bundle \mbox{isomorphism} $\varphi\mapsto\widetilde\varphi$
that intertwines the spin connections (Proposition~\ref{prop:spin-isomorphism}).
By \eqref{eq:MIT-transport}, $P_+\varphi=0$ is equivalent to
$\widetilde P_-\widetilde\varphi=0$. For such spinors,
Proposition~\ref{prop:Dirac-comparison} gives
\[
 \int_\Sigma|\Ds\varphi|^2\dd
       -\int_{\partial\Sigma}|\varphi|^2\ds
 =\int_\Sigma k^2\bigl(|\Dt\widetilde\varphi|^2
                            -|\widetilde\varphi|^2\bigr)\dd.
\]
It remains to show that the right-hand side is nonnegative.
Let $\lambda>0$ be the minimum of $\|\Dt\widetilde\varphi\|_{L^2(\widetilde\Sigma)}$
over $\widetilde\varphi\in H^1(\Sp\widetilde\Sigma)$ with
$\widetilde P_-\widetilde\varphi=0$ and $\|\widetilde\varphi\|_{L^2(\widetilde\Sigma)}=1$.
From a minimizer $\widetilde\varphi$ and $\Dt\widetilde\varphi$ we construct
two spinors satisfying
\[
 \Dt\widetilde\theta_j=-\lambda\widetilde\theta_j
 \quad\text{in }\widetilde\Sigma,\qquad
 i\gamma(F)\widetilde\theta_1=\widetilde\theta_2
 \quad\text{on }\partial\Sigma,
\]
where $\gamma$ denotes Euclidean Clifford multiplication.

In a common frame of Killing spinors with constant $+\frac{1}{2}$,
the Dirichlet energy of the coefficients of $\widetilde\theta_j$ is
$\lambda(\lambda-1)\|\widetilde\theta_j\|_{L^2(\widetilde\Sigma)}^2$
plus a boundary term by Proposition~\ref{prop:Killing-integration}.
Summing over $j$ cancels the mixed terms.
The complementary MIT conditions on $\widetilde\varphi$ and
$\Dt\widetilde\varphi$ reduce the total boundary term to
$\frac{1}{2}\sum_{j=1}^2\|\widetilde\theta_j\|_{L^2(\partial\Sigma,ds)}^2$.

\goodbreak
To preserve the boundary relation, we subtract the boundary
means of the coefficients \mbox{together} with suitable linear
combinations of the coordinate functions of $F$.
Summed over both spinors, the Dirichlet energy minus half
the squared boundary $L^2$ norm remains \mbox{unchanged.}
The Steklov inequality with $\sigma_1\geq\frac{1}{2}$ then
gives $\lambda(\lambda-1)\geq0$, hence $\lambda\geq1$.
The energy comparison and \eqref{eq:intro-Dirac-DN} now give
$\lambda_1(\mathcal T^\Sigma)\geq1$, with equality by
Lemma~\ref{lem:parallel-spinors}.

The second implication holds in any genus. Since the disk case
is immediate, we assume that $F(\Sigma)$ is nonplanar.
If $\lambda_1(\mathcal T^\Sigma)=1$, Lemma~\ref{lem:DN-harmonic-characterization}
implies that every smooth harmonic spinor $\psi$ satisfies
\[
 \frac{1}{2}\int_{\partial\Sigma}|\psi|^2\ds
 \geq\int_\Sigma|\psi|^2\dd.
\]
Given a real first Steklov eigenfunction $f$, we seek a harmonic spinor
\[
 \psi=a\xi+b\gamma(N)\xi+\gs(X)\xi
\]
with boundary conditions $b=0$ and $g^\Sigma(X,\nu)=\partial_\nu f$.
Here $\xi$ is the restriction of a parallel Euclidean unit spinor,
$a,b$ are real functions with $\int_\Sigma a\dd=0$, and $X$ is a
real tangent field.
The Dirac equation and the prescribed conormal component of $X$
imply that $X-\grad f$ is a Neumann harmonic field.
By the Hodge decomposition, we can solve for $a,b$ precisely
when $AX$ is $L^2$-orthogonal to all such fields, where $A$ is
the shape operator. These conditions give a symmetric linear
system for the coefficients of $X-\grad f$. The harmonic spinor
inequality implies that its matrix is invertible
(Lemma~\ref{lem:harmonic-nondegeneracy}).
Applying the inequality again to the spinor constructed in
Proposition~\ref{prop:harmonic-boundary-data} and using
Proposition~\ref{prop:integration}, we obtain
\[
 \sigma_1(\sigma_1-1)\int_{\partial\Sigma}f^2\ds
 \geq\int_\Sigma\bigl(|X-\grad f|^2+2b^2\bigr)\dd.
\]
Since $0<\sigma_1\leq1$, we get $\sigma_1=1$, $X=\grad f$, and $b=0$.
The identity $\grad a=-A\grad f$ and the Codazzi
equations give a vector $c\in\R^3$ such that $f-\ip{F}{c}$ is
constant on a nonempty open set.
Unique continuation and the Steklov boundary condition
then give \mbox{$f=\ip{F}{c}$ on $\Sigma$.}

For embedded annuli, the Fraser--Li bound and
\eqref{eq:annulus-implications} give $\sigma_1=1$.
Theorem~\ref{thm:main} follows from the rigidity theorem
of Fraser and Schoen~\cite[Theorem~1.2]{FS}.

The paper is organized as follows. Sections~\ref{sec:preliminaries}
and~\ref{sec:spinors} describe the Gauss map and establish the
spinorial energy identities. We prove Theorem~\ref{thm:MIT-to-Steklov} in
Section~\ref{sec:forms}, Proposition~\ref{prop:MIT} in
Section~\ref{sec:boundary}, and Theorem~\ref{thm:main} in
Section~\ref{sec:proof}. Appendix~\ref{app:Dirac-DN} characterizes
$\lambda_1(\mathcal T^\Sigma)$ in terms of harmonic spinors.

\smallskip
\noindent\textbf{Acknowledgements.}
The author thanks Professor Yalong Shi for suggesting this problem.

\section{Free boundary minimal surfaces and the Gauss map}
\label{sec:preliminaries}

Throughout the paper, $F\colon\Sigma\to\overline{\B^3}$ denotes a
smooth free boundary minimal immersion of a compact connected
oriented surface with nonempty boundary. We use the induced metric
$g^\Sigma=F^*g_{\R^3}$, write $\nu$ for the outward unit conormal,
and set $\Delt=-\Div\grad$.

The minimality and free boundary conditions read
\begin{equation}\label{eq:coordinates}
 \Delt F=0\quad\text{in }\Sigma,\qquad
 |F|=1,\quad dF(\nu)=F\quad\text{on }\partial\Sigma.
\end{equation}
Since $\Delt|F|^2=-2|dF|^2=-4$, the maximum principle gives
$|F|<1$ in the interior. Thus $F^{-1}(S^2)=\partial\Sigma$.

We choose the unit normal $N$ so that $(dF(e_1),dF(e_2),N)$ is
positively oriented in $\R^3$ for every local positive orthonormal
frame $(e_1,e_2)$ on $\Sigma$. Let $J$ be rotation by $\frac{\pi}{2}$
in the oriented tangent planes, so that $Je_1=e_2$ and $Je_2=-e_1$.

For the shape operator $A$ and the second fundamental form
$\mathrm{II}$, we use the conventions
\[
 dN(X)=-dF(AX),\qquad \mathrm{II}(X,Y)=g^\Sigma(AX,Y).
\]
\goodbreak
We use $\nabla$ on $\R^3$ and $\ns$ on $\Sigma$ for both the Levi--Civita
and spin connections. Unless specified otherwise, norms, $dA$, and $ds$
refer to $g^\Sigma$.

The principal curvatures are $\pm k$, where $k=\frac{|A|}{\sqrt{2}}$,
and the Gauss curvature is $-k^2$. Since $A$ is symmetric and
trace-free, $A^2=k^2\Id$ and $AJ=-JA$.

\goodbreak
Along $\partial\Sigma$, set $\tau=J\nu$. Differentiating
$dF(\nu)=F$ along $\tau$ gives
\[
 dF(\ns_\tau\nu)+\mathrm{II}(\tau,\nu)N=dF(\tau).
\]
Comparing the normal and tangential components, we obtain
\begin{equation}\label{eq:conormal-derivative}
 \mathrm{II}(\tau,\nu)=0,\qquad \ns_\tau\nu=\tau.
\end{equation}

The first positive eigenvalue of the Steklov problem
\[
 \Delt f=0\quad\text{in }\Sigma,\qquad
 \partial_\nu f=\sigma f\quad\text{on }\partial\Sigma
\]
has the variational characterization
\begin{equation}\label{eq:Steklov}
 \sigma_1=\inf_{\substack{f\in H^1(\Sigma),\ \int_{\partial\Sigma}f\ds=0\\
                         f|_{\partial\Sigma}\not\equiv0}}
       \frac{\int_\Sigma|\grad f|^2\dd}
            {\int_{\partial\Sigma}f^2\ds}.
\end{equation}
By \eqref{eq:coordinates}, the coordinate functions of $F$ satisfy
these equations with $\sigma=1$, so $\sigma_1\leq1$.

For any tangent field $Y$, we have
$\frac{1}{2}Y(|F|^2)=\ip{F}{dF(Y)}$ and
$Y\ip{F}{N}=-\ip{F}{dF(AY)}$. Since $A$ is symmetric,
\begin{equation}\label{eq:support}
 \frac{1}{2}dF(\grad |F|^2)=F-\ip{F}{N}N,\qquad
 \grad\ip{F}{N}=-\frac{1}{2}A\grad |F|^2.
\end{equation}
On $\partial\Sigma$, we have $\ip{F}{N}=0$ and $\grad |F|^2=2\nu$
by \eqref{eq:coordinates}. Integrating $\Delt F=0$ and
$\Delt|F|^2=-4$, we find
\begin{equation}\label{eq:balance}
 \int_{\partial\Sigma}F\ds=0,\qquad
 |\partial\Sigma|=2|\Sigma|.
\end{equation}

To compare the MIT conditions along $F$ and $N$ on an annulus, we need
$\mathrm{II}(\nu,\nu)$ to have the same sign on both boundary circles.\par\nobreak
\begin{lemma}[The Gauss map of an annulus]\label{lem:Hopf}
If $\Sigma$ is an annulus, then $k>0$ and $N$ is an immersion up to
the boundary. We can choose the orientation so that
\begin{equation}\label{eq:boundary-geometry}
 A\nu=k\nu,\qquad A\tau=-k\tau
                  \quad\text{on }\partial\Sigma.
\end{equation}
\end{lemma}

\begin{proof}
Choose conformal coordinates on the annulus so that
\[
 \Sigma=[0,T]\times(\R/2\pi\mathbb Z),\qquad
 g^\Sigma=e^{2\rho}(dt^2+d\theta^2).
\]
In the local coordinate $z=t+i\theta$, the Hopf differential is $q\,dz^2$, where
\[
 q=\mathrm{II}(\partial_z,\partial_z)
 =\frac{1}{2}\bigl(\ip{F_{tt}}{N}-i\ip{F_{t\theta}}{N}\bigr).
\]
Here $\ns_{\partial_{\bar z}}\partial_z=0$ and
$\ns_{\partial_z}\partial_z=2\rho_z\partial_z$. Since
$\mathrm{II}(\partial_{\bar z},\partial_z)=0$ by minimality, the Codazzi equations give
\[
 \partial_{\bar z}q
 =(\ns_{\partial_{\bar z}}\mathrm{II})(\partial_z,\partial_z)
 =(\ns_{\partial_z}\mathrm{II})(\partial_{\bar z},\partial_z)=0.
\]
Thus $q$ is holomorphic and $2\pi i$-periodic. On both boundary circles,
$\nu=\pm e^{-\rho}\partial_t$, so \eqref{eq:conormal-derivative} gives
$\mathrm{II}(\partial_t,\partial_\theta)=0$. Hence $\operatorname{Im}q$
vanishes on the boundary and therefore on the annulus by the maximum
principle. It follows that $q\in \mathbb{R}$ is a constant.

If $q=0$, then $A\equiv0$ and $F$ maps $\Sigma$ isometrically onto
an equatorial disk, which is impossible for an annulus.
Choosing the orientation so that $q>0$, we obtain
\[
 A\partial_t=k\partial_t,\qquad
 A\partial_\theta=-k\partial_\theta,\qquad
 k=2qe^{-2\rho}>0.
\]
Hence $dN=-dF\circ A$ has rank two everywhere, and
\eqref{eq:boundary-geometry} follows.
\end{proof}

\goodbreak
\begin{samepage}
On an annulus we fix this choice of $N$. The identities $dN=-dF\circ A$
and $A^2=k^2\Id$ give
\[
 \widetilde g=N^*g_{S^2}=k^2g^\Sigma.
\]
Write $\widetilde\Sigma$ for the annulus with this metric and the
orientation induced by $N$ from the outwardly oriented sphere.
This orientation is opposite to that of $\Sigma$ since $\det(-A)=-k^2$.
The map $N$ is a local isometry in the interior, so $\widetilde\Sigma$
has Gauss curvature $1$.
\end{samepage}

\goodbreak
\section{Spinors along the immersion and its Gauss map}
\label{sec:spinors}

We write $\ip{\cdot}{\cdot}$ for the Euclidean inner product on
$\R^3$ and the Hermitian product on spinors, linear in its first entry.
On $\Sigma$, we use the spin structure induced by $F$, and on
$\widetilde\Sigma$, the one induced by $\iota\circ N$, where
$\iota\colon S^2\hookrightarrow\R^3$ is the inclusion.
All statements involving $\widetilde\Sigma$ concern the annular case.

\subsection{Induced spin structures and the spinorial Gauss formula}

Let $\mathcal P$ be the two-dimensional complex space of parallel
spinors on $\R^3$. Evaluation identifies $\Sp\R^3$ with
$\R^3\times\mathcal P$. We choose Euclidean Clifford multiplication
$\gamma$ so that
\[
 \gamma(E_1)\gamma(E_2)\gamma(E_3)=\Id
\]
for the standard positive orthonormal frame. For $V,W\in\R^3$,
\[
 \gamma(V)^*=-\gamma(V),\qquad
 \gamma(V)\gamma(W)+\gamma(W)\gamma(V)=-2\ip{V}{W}\Id,
\]
where the superscript $*$ denotes the Hermitian adjoint.
In particular, for $a\in\R$,
\begin{equation}\label{eq:spinor-norm}
 (a\Id+\gamma(W))^*(a\Id+\gamma(W))=(a^2+|W|^2)\Id.
\end{equation}

For an annulus, the unit normal $N$ to $F$ is also the outward unit
normal to $\iota\circ N$. Identifying tangent vectors to $S^2$ with
their images under $d\iota$, we have
\[
 d(\iota\circ N)(X)=dN(X)=-dF(AX).
\]
For local positive orthonormal frames $(e_1,e_2)$ on $\Sigma$ and
$(\widetilde e_1,\widetilde e_2)$ on $\widetilde\Sigma$, the
corresponding positive Euclidean frames are
\[
 (dF(e_1),dF(e_2),N),\qquad
 (dN(\widetilde e_1),dN(\widetilde e_2),N).
\]
The transition functions of local spin lifts lie in the subgroup
$\mathrm{Spin}(2)\subset\mathrm{Spin}(3)$ fixing the last frame vector.
The local identifications with Euclidean spinors thus agree on overlaps.
On $\widetilde\Sigma$, the spin structure induced by
$\iota\circ N$ coincides with that induced from $S^2$ by $N$.

Let $(M,g)$ denote either $(\Sigma,g^\Sigma)$ or
$(\widetilde\Sigma,\widetilde g)$. We write $\gamma^M$ for Clifford
multiplication and $\nabla^M$ for both the Levi--Civita and spin
connections. With $\gamma(X)=\gamma(dF(X))$ for $X\in T\Sigma$,
the Clifford actions satisfy
\begin{equation}\label{eq:Euclidean-intertwining}
\begin{gathered}
 \gs(X)=\gamma(X)\gamma(N)=\gamma(JX),\qquad
 \gt(X)=\gamma(dN(X))\gamma(N),\\
 \gamma^M(X)^*=-\gamma^M(X),\qquad
 \gamma^M(X)\gamma^M(Y)+\gamma^M(Y)\gamma^M(X)=-2g(X,Y)\Id.
\end{gathered}
\end{equation}
Indeed, $\gamma(e_1)\gamma(e_2)=-\gamma(N)$ by our orientation
convention. Expanding $X,Y$ in~$(e_1,e_2)$~gives
\begin{equation}\label{eq:ambient-surface-product}
\begin{aligned}
 \gs(X)\gamma(Y)&=-g^\Sigma(JX,Y)\Id+g^\Sigma(X,Y)\gamma(N),\\
 \gs(X)\gs(Y)&=-g^\Sigma(X,Y)\Id-g^\Sigma(JX,Y)\gamma(N).
\end{aligned}
\end{equation}
The spin connection preserves the Hermitian product and is
compatible with Clifford multiplication. For tangent fields $X,Y$
and spinors $\varphi,\psi$ on $M$, this means
\begin{equation}\label{eq:clifford-leibniz}
\begin{aligned}
 X\ip{\varphi}{\psi}
 &=\ip{\nabla^M_X\varphi}{\psi}+\ip{\varphi}{\nabla^M_X\psi},\\
 \nabla^M_X\bigl(\gamma^M(Y)\varphi\bigr)
 &=\gamma^M(\nabla^M_XY)\varphi+\gamma^M(Y)\nabla^M_X\varphi.
\end{aligned}
\end{equation}
In a local orthonormal frame $(u_1,u_2)$,
$D^M=\sum_j\gamma^M(u_j)\nabla^M_{u_j}$. The square $(D^M)^2$ denotes
the second-order differential expression. The indices $a$ and $j$
range over $\{1,2\}$.

\goodbreak
For the spinorial Gauss formula, see
Bourguignon et al.~\cite[Sec.~2.4.1]{BourguignonHijaziEtAl} and
Hijazi, Montiel, and Zhang~\cite[Eq.~(7) and Proposition~1]{HijaziMontielZhang}.\par\nobreak
\begin{proposition}[Spinorial Gauss formula]\label{prop:spin-gauss}
Let $\Phi$ be a smooth spinor on $\R^3$ and $X$ a tangent field
on $\Sigma$. Locally choose a Euclidean vector field $\bar X$ with
$\bar X\circ F=dF(X)$ and, for an annulus, a field $\widehat X$
with $\widehat X\circ\iota\circ N=dN(X)$. Then
\begin{align}
 \ns_X(\Phi\circ F)
 &=(\nabla_{\bar X}\Phi)\circ F
   -\frac{1}{2}\gs(AX)(\Phi\circ F),\label{eq:spin-Gauss}\\
 \nt_X(\Phi\circ\iota\circ N)
 &=(\nabla_{\widehat X}\Phi)\circ\iota\circ N
   +\frac{1}{2}\gt(X)(\Phi\circ\iota\circ N).\label{eq:sphere-gauss}
\end{align}
Clifford multiplication by $N$ is parallel and anticommutes with
the Dirac operator on each surface. In particular,
\begin{equation}\label{eq:normal-action}
 \ns_X(\gamma(N)\varphi)=\gamma(N)\ns_X\varphi,\qquad
 \Ds(\gamma(N)\varphi)=-\gamma(N)\Ds\varphi.
\end{equation}
\end{proposition}

\begin{proof}
Locally extend the frame along $F$ to a Euclidean
orthonormal frame $(\bar e_1,\bar e_2,\bar N)$. In a spin lift,
the tangential terms of the Euclidean spin connection give the
surface connection since $\gamma(X)\gamma(Y)=\gs(X)\gs(Y)$
for tangent vectors $X,Y$.
For the mixed terms, we use
\[
 (\nabla_{\bar X}\bar e_j)\circ F
 =dF(\ns_X e_j)+\mathrm{II}(X,e_j)N.
\]
Writing $\varphi=\Phi\circ F$, we obtain
\[
 (\nabla_{\bar X}\Phi)\circ F-\ns_X\varphi
 =\frac{1}{2}\sum_j\mathrm{II}(X,e_j)\gamma(e_j)\gamma(N)\varphi
 =\frac{1}{2}\gs(AX)\varphi.
\]
For $\iota\circ N$, the derivative of the normal in the direction
$X$ is $dN(X)=d(\iota\circ N)(X)$, so the shape operator is
$-\Id$. The same computation gives \eqref{eq:sphere-gauss}.

For either surface, choose a positive orthonormal frame $(u_1,u_2)$
geodesic at the point in question. By \eqref{eq:clifford-leibniz},
\[
 \nabla^M_X(\gamma(N)\varphi)
 =-\nabla^M_X\bigl(\gamma^M(u_1)\gamma^M(u_2)\varphi\bigr)
 =\gamma(N)\nabla^M_X\varphi
\]
at that point. Anticommutation with the Dirac operator follows from
\[
 D^M(\gamma(N)\varphi)
 =\sum_j\gamma^M(u_j)\gamma(N)\nabla^M_{u_j}\varphi
 =-\gamma(N)D^M\varphi.\qedhere
\]
\end{proof}

\subsection{Harmonic spinors and Killing spinors}

Fix an orthonormal basis $\xi_1,\xi_2$ of $\mathcal P$. Set
\[
\begin{aligned}
 \chi_a^+&=\xi_a\circ F,
 &\chi_a^-&=\gamma(N)\chi_a^+,\\
 \widetilde\chi_a^+&=\xi_a\circ\iota\circ N,
 &\widetilde\chi_a^-&=\gamma(N)\widetilde\chi_a^+.
\end{aligned}
\]

\begin{proposition}\label{prop:frames}
For each $\varepsilon=\pm1$, the spinors $\chi_a^\varepsilon$
form a global unitary frame of harmonic spinors on $\Sigma$,
and $\widetilde\chi_a^\varepsilon$ form a global unitary frame
of Killing spinors on $\widetilde\Sigma$. More precisely,
\begin{alignat}{2}
 \ns_X\chi_a^\varepsilon
 &=-\frac{\varepsilon}{2}\gs(AX)\chi_a^\varepsilon,
 &\qquad \Ds\chi_a^\varepsilon&=0,\label{eq:surface-frame-connections}\\
 \nt_X\widetilde\chi_a^\varepsilon
 &=\frac{\varepsilon}{2}\gt(X)\widetilde\chi_a^\varepsilon,
 &\qquad \Dt\widetilde\chi_a^\varepsilon
 &=-\varepsilon\widetilde\chi_a^\varepsilon.\label{eq:Killing-along-N}
\end{alignat}
Moreover, $\Ds(\gamma(F)\xi)=2\gamma(N)\xi$ for every
$\xi=\Xi\circ F$ with $\Xi\in\mathcal P$.
\end{proposition}

\begin{proof}
Evaluation and Clifford multiplication by $N$ are unitary.
For $\varepsilon=1$, the connection formulas follow from
\eqref{eq:spin-Gauss} and \eqref{eq:sphere-gauss} since $\nabla\xi_a=0$.

For $\varepsilon=-1$, we use that $\gamma(N)$ is parallel and
anticommutes with $\gs(X)$ and $\gt(X)$ by Proposition~\ref{prop:spin-gauss}
and \eqref{eq:Euclidean-intertwining}.
The Clifford relations and the symmetry of $A$ give
\[
 \sum_j\gs(e_j)\gs(Ae_j)=-(\tr A)\Id=0,\qquad
 \sum_j\gt(\widetilde e_j)^2=-2\Id.
\]
Taking Clifford traces now gives the Dirac equations.

Let $R$ be the position vector field on $\R^3$. For $\Xi\in\mathcal P$
and a Euclidean vector field $Y$, we have $\nabla_Y(\gamma(R)\Xi)=\gamma(Y)\Xi$.
Since $(\gamma(R)\Xi)\circ F=\gamma(F)\xi$, \eqref{eq:spin-Gauss} gives
\begin{align*}
 \ns_X(\gamma(F)\xi)
 &=(\nabla_{\bar X}(\gamma(R)\Xi))\circ F
       -\frac{1}{2}\gs(AX)\gamma(F)\xi\\
 &=\gamma(X)\xi-\frac{1}{2}\gs(AX)\gamma(F)\xi.
\end{align*}
Taking the Clifford trace and using $\tr A=0$ and
\eqref{eq:ambient-surface-product}, we obtain
\[
 \Ds(\gamma(F)\xi)=\sum_j\gs(e_j)\gamma(e_j)\xi=2\gamma(N)\xi.\qedhere
\]
\end{proof}

For $\varepsilon=\pm1$ and $\varphi\in C^\infty(\Sp\Sigma)$, write
\begin{equation}\label{eq:Killing-coefficients}
 f_a^\varepsilon=\ip{\varphi}{\chi_a^\varepsilon},\qquad
 \varphi=\sum_a f_a^\varepsilon\chi_a^\varepsilon.
\end{equation}

\subsection{Comparison of the spin connections and Dirac operators}

On an annulus, we compare the spin connections via the unitary evaluation maps
\[
\begin{aligned}
 \operatorname{ev}_F&\colon\Sigma\times\mathcal P
       \longrightarrow\Sp\Sigma,
 &\operatorname{ev}_F(p,\Xi)&=\Xi(F(p)),\\
 \operatorname{ev}_N&\colon\widetilde\Sigma\times\mathcal P
       \longrightarrow\Sp\widetilde\Sigma,
 &\operatorname{ev}_N(p,\Xi)&=\Xi(N(p)).
\end{aligned}
\]
Parallel transport in $\R^3$ from $F(p)$ to $N(p)$ gives a bundle
isomorphism over the identity,
\begin{equation}\label{eq:spinor-isomorphism}
 \mathscr I=\operatorname{ev}_N\circ\operatorname{ev}_F^{-1}
      \colon\Sp\Sigma\longrightarrow\Sp\widetilde\Sigma,\qquad
 \widetilde\varphi=\mathscr I\varphi.
\end{equation}
Euclidean Clifford multiplication is parallel. Thus, for every
smooth $W\colon\Sigma\to\R^3$,
\begin{equation}\label{eq:ambient-transport}
 \gamma(W)\mathscr I=\mathscr I\gamma(W).
\end{equation}
Taking $W=N$ and using \eqref{eq:Killing-coefficients} gives
\begin{equation}\label{eq:common-coefficients}
 \widetilde\chi_a^\varepsilon=\mathscr I\chi_a^\varepsilon,
 \qquad
 \widetilde\varphi=\sum_a f_a^\varepsilon\widetilde\chi_a^\varepsilon.
\end{equation}

\begin{proposition}\label{prop:spin-isomorphism}
Let $\Sigma$ be an annulus. For every smooth tangent field $X$
and smooth spinor~$\varphi$ on $\Sigma$,
\begin{equation}\label{eq:Gauss-identification}
 \gt(X)\widetilde\varphi=-\mathscr I(\gs(AX)\varphi),\qquad
 \nt_X\widetilde\varphi=\mathscr I(\ns_X\varphi).
\end{equation}
The Dirac operators satisfy
\begin{equation}\label{eq:Gauss-Dirac}
 \Dt\widetilde\varphi
 =-\frac{1}{k^2}\mathscr I\!\Bigl(
               \sum_j\gs(Ae_j)\ns_{e_j}\varphi\Bigr).
\end{equation}
\end{proposition}

\begin{proof}
Since $dN(X)=-dF(AX)$, \eqref{eq:Euclidean-intertwining} and
\eqref{eq:ambient-transport} give
\[
 \gt(X)\widetilde\varphi
 =\gamma(dN(X))\gamma(N)\mathscr I\varphi
 =-\mathscr I\bigl(\gamma(AX)\gamma(N)\varphi\bigr)
 =-\mathscr I(\gs(AX)\varphi).
\]
Differentiating \eqref{eq:Killing-coefficients} and
\eqref{eq:common-coefficients} using Proposition~\ref{prop:frames} gives
\begin{align*}
 \ns_X\varphi
 &=\sum_a X(f_a^\varepsilon)\chi_a^\varepsilon
      -\frac{\varepsilon}{2}\gs(AX)\varphi,\\
 \nt_X\widetilde\varphi
 &=\sum_a X(f_a^\varepsilon)\widetilde\chi_a^\varepsilon
      +\frac{\varepsilon}{2}\gt(X)\widetilde\varphi.
\end{align*}
The first identity in \eqref{eq:Gauss-identification} now gives
\[
 \nt_X\widetilde\varphi
 =\mathscr I\Bigl(\sum_a X(f_a^\varepsilon)\chi_a^\varepsilon
       -\frac{\varepsilon}{2}\gs(AX)\varphi\Bigr)
 =\mathscr I(\ns_X\varphi).
\]

Taking the Clifford trace in the positive orthonormal frame
$\bigl(\frac{e_1}{k},-\frac{e_2}{k}\bigr)$ on $\widetilde\Sigma$
and using \eqref{eq:Gauss-identification}, we obtain
\[
 \Dt\widetilde\varphi
 =\frac{1}{k^2}\sum_j\gt(e_j)\nt_{e_j}\widetilde\varphi
 =-\frac{1}{k^2}\mathscr I\!\Bigl(
       \sum_j\gs(Ae_j)\ns_{e_j}\varphi\Bigr).\qedhere
\]
\end{proof}

\setlength{\jot}{4.5pt}
\setlength{\abovedisplayskip}{7.75pt plus 2pt minus 1.5pt}
\setlength{\belowdisplayskip}{\abovedisplayskip}
\setlength{\abovedisplayshortskip}{3.75pt plus 1.5pt minus 1pt}
\setlength{\belowdisplayshortskip}{5.25pt plus 1.5pt minus 1pt}
\setlength{\parskip}{1pt plus 0.5pt}
\subsection{The MIT boundary conditions and the Dirac energies}
\label{subsec:MIT}

Since $i\gs(\nu)$ is a self-adjoint involution, $P_+$ and $P_-$
are complementary orthogonal projections. By \eqref{eq:MIT},
\[
 P_\pm\varphi=0\quad\Longleftrightarrow\quad
 \gs(\nu)\varphi=\pm i\varphi
 \qquad\text{on }\partial\Sigma.
\]
By the Clifford relations and \eqref{eq:normal-action}, $\gamma(N)$
interchanges the two MIT conditions and preserves the quotient
in \eqref{eq:intro-Dirac-DN}.
Reversing the orientation of $\Sigma$ changes the signs of $N$,
$A$, and $\gs$. Under the Euclidean identification, $\ns$ is
unchanged by \eqref{eq:spin-Gauss}. Thus $\Ds$ changes sign and
$P_+$ and $P_-$ are interchanged,
so $\lambda_1(\mathcal T^\Sigma)$ is independent of the orientation.

With the outward unit conormal $\nu$, Green's formula for
$\varphi,\psi\in H^1(\Sp\Sigma)$ reads
\begin{equation}\label{eq:Green}
 \int_\Sigma\bigl(\ip{\Ds\varphi}{\psi}
             -\ip{\varphi}{\Ds\psi}\bigr)\dd
 =\int_{\partial\Sigma}\ip{\gs(\nu)\varphi}{\psi}\ds.
\end{equation}

Let $\Ds_\pm$ be the MIT realizations of $\Ds$ in $L^2(\Sp\Sigma)$ with domains
\[
 \operatorname{Dom}(\Ds_\pm)
 =\{\varphi\in H^1(\Sp\Sigma)\mid
           P_\pm\varphi=0\ \text{on }\partial\Sigma\}.
\]
B\"ar~\cite[Proposition~1]{BarFill} uses the inward normal, so his
$P^+$ is our $P_-$. For $\lambda=0$ and homogeneous boundary
data, his result implies that $\Ds_-$ is bijective.
By \eqref{eq:MIT}, \eqref{eq:Euclidean-intertwining}, and \eqref{eq:normal-action},
\[
 P_-\gamma(N)=\gamma(N)P_+,\qquad
 \Ds\gamma(N)=-\gamma(N)\Ds,
\]
so $\Ds_+$ is bijective as well.

The boundary term in Green's formula~\eqref{eq:Green} vanishes for
complementary MIT conditions. Thus \mbox{$\Ds_\mp\subset(\Ds_\pm)^*$}. Since both MIT
realizations are surjective, their adjoints are injective. For $v\in\operatorname{Dom}((\Ds_\pm)^*)$,
surjectivity of $\Ds_\mp$ gives $w\in\operatorname{Dom}(\Ds_\mp)$ with
\[
 (\Ds_\pm)^*v=\Ds_\mp w=(\Ds_\pm)^*w.
\]
Hence $v=w$, proving
\begin{equation}\label{eq:complementary-adjoint}
 (\Ds_\pm)^*=\Ds_\mp,\qquad
 \operatorname{Dom}((\Ds_\pm)^*)
 =\{v\in H^1(\Sp\Sigma)\mid P_\mp v=0\ \text{on }\partial\Sigma\}.
\end{equation}

With the $H^1$ norm on $\operatorname{Dom}(\Ds_\pm)$, the bounded inverse theorem gives
\begin{equation}\label{eq:MIT-estimate}
 \|\varphi\|_{H^1}\leq C\|\Ds\varphi\|_{L^2}
 \qquad\text{if } P_\pm\varphi=0\ \text{on }\partial\Sigma.
\end{equation}
Both MIT boundary conditions are elliptic and $\infty$-regular
\cite[proof of Proposition~1]{BarFill}.
In particular, for every integer $m\geq0$,
\[
 \varphi\in\operatorname{Dom}(\Ds_\pm),\qquad
 \Ds\varphi\in H^m\quad\Longrightarrow\quad
 \varphi\in H^{m+1}.
\]
For details, see B\"ar and Ballmann~\cite[Theorem~7.17,
Corollary~7.23, Proposition~7.24, \mbox{and Example~7.26}]{BarBallmann}.

For $\varphi\in\operatorname{Dom}(\Ds_\pm)$, choose smooth spinors
$\psi_n\to\Ds\varphi$ in $L^2$. Then $\varphi_n=(\Ds_\pm)^{-1}\psi_n$ are smooth, and
\eqref{eq:MIT-estimate} gives
\[
 \|\varphi_n-\varphi\|_{H^1}
 \leq C\|\psi_n-\Ds\varphi\|_{L^2}\longrightarrow0.
\]

To evaluate the boundary term in the Dirac energy comparison,
let $s=\pm1$ and take a smooth spinor $\varphi$ satisfying
$P_{-s}\varphi=0$ on $\partial\Sigma$. Differentiating
$i\gs(\nu)\varphi=s\varphi$ along $\tau$ and using
\eqref{eq:clifford-leibniz} and $\ns_\tau\nu=\tau$
from \eqref{eq:conormal-derivative}, we obtain
\[
 2sP_{-s}\ns_\tau\varphi
 =(s\Id-i\gs(\nu))\ns_\tau\varphi=i\gs(\tau)\varphi.
\]
Multiplying by $\gamma(N)$ and using
$\gamma(N)P_{-s}=P_s\gamma(N)$ and \eqref{eq:ambient-surface-product}, we find
\[
 2sP_s\gamma(N)\ns_\tau\varphi
 =i\gamma(N)\gs(\tau)\varphi=i\gs(\nu)\varphi=s\varphi.
\]
Since $P_s^*=P_s$ and $P_s\varphi=\varphi$, this gives
\begin{equation}\label{eq:tangential-boundary}
 P_s\gamma(N)\ns_\tau\varphi=\frac{1}{2}\varphi,\qquad
 \ip{\gamma(N)\ns_\tau\varphi}{\varphi}=\frac{1}{2}|\varphi|^2.
\end{equation}

\pagebreak[3]
\begin{samepage}
\begin{lemma}\label{lem:parallel-spinors}
Let $\xi,\zeta$ be the restrictions along $F$ of parallel spinors
on $\R^3$. The spinor
\begin{equation}\label{eq:parallel-spinors}
 \varphi=(\Id+i\gamma(N)\gamma(F))\xi
                 +(\gamma(N)+i\gamma(F))\zeta
\end{equation}
satisfies
\begin{equation}\label{eq:position-surface}
\begin{alignedat}{3}
 \Ds\varphi&=2i\bigl(\xi+\gamma(N)\zeta\bigr),
 &\qquad (\Ds)^2\varphi&=0
 &\qquad &\text{in }\Sigma,\\
 P_+\varphi&=0,
 &\qquad P_-\Ds\varphi&=i\varphi
 &\qquad &\text{on }\partial\Sigma.
\end{alignedat}
\end{equation}
In particular, $1$ is an eigenvalue of the operator $\mathcal T^\Sigma$
defined in \eqref{eq:Dirac-DN}.
\end{lemma}
\end{samepage}

\begin{proof}
Since $\xi$ and $\gamma(N)\zeta$ are harmonic, Proposition~\ref{prop:frames}
and \eqref{eq:normal-action} give
\[
 \Ds\varphi=-i\gamma(N)\Ds(\gamma(F)\xi)+i\Ds(\gamma(F)\zeta)
 =2i\bigl(\xi+\gamma(N)\zeta\bigr).
\]
Hence $(\Ds)^2\varphi=0$. On $\partial\Sigma$, we have $dF(\nu)=F$
and $F\perp N$ by \eqref{eq:coordinates}. Thus \eqref{eq:MIT} gives
\[
 \varphi=(\Id-i\gs(\nu))\bigl(\xi+\gamma(N)\zeta\bigr)
        =2P_-\bigl(\xi+\gamma(N)\zeta\bigr).
\]
Consequently,
\[
 P_+\varphi=0,\qquad
 P_-\Ds\varphi=2iP_-\bigl(\xi+\gamma(N)\zeta\bigr)=i\varphi.
\]

To obtain a nonzero boundary trace, take $\zeta=0$ and $\xi\ne0$
in \eqref{eq:parallel-spinors}. By \eqref{eq:position-surface},
\[
 \eta:=\varphi|_{\partial\Sigma}
 =-iP_-\Ds\varphi=2P_-\xi.
\]
Since $\Ds\xi=0$ by \eqref{eq:surface-frame-connections}, Green's
formula~\eqref{eq:Green} gives
\[
 \int_{\partial\Sigma}\ip{\gs(\nu)\xi}{\xi}\ds
 =\int_\Sigma\bigl(\ip{\Ds\xi}{\xi}
                  -\ip{\xi}{\Ds\xi}\bigr)\dd=0.
\]
Using $P_-^*P_-=P_-$ and \eqref{eq:MIT}, we obtain
\[
\begin{aligned}
 \int_{\partial\Sigma}|\eta|^2\ds
 &=4\int_{\partial\Sigma}\ip{P_-\xi}{\xi}\ds\\
 &=2\int_{\partial\Sigma}|\xi|^2\ds
   -2i\int_{\partial\Sigma}\ip{\gs(\nu)\xi}{\xi}\ds\\
 &=2\int_{\partial\Sigma}|\xi|^2\ds=2|\partial\Sigma|\,|\xi|^2>0.
\end{aligned}
\]
Since $\varphi$ solves \eqref{eq:Dirac-Dirichlet} with trace $\eta$,
\eqref{eq:Dirac-DN} gives
\[
 \mathcal T^\Sigma\eta=-iP_-\Ds\varphi=\eta.\qedhere
\]
\end{proof}

We now compare the MIT conditions on $\Sigma$ and $\widetilde\Sigma$. Since $\widetilde g=k^2g^\Sigma$,
\begin{equation}\label{eq:measures}
 dA_{\widetilde g}=k^2\,dA,\qquad
 ds_{\widetilde g}=k\,ds,\qquad
 \widetilde\nu=\frac{\nu}{k},
\end{equation}
where $\widetilde\nu$ is the outward unit conormal of
$\widetilde\Sigma$. By \eqref{eq:coordinates} and \eqref{eq:boundary-geometry},
\[
 dN(\widetilde\nu)=-\frac{1}{k}dF(A\nu)=-F,\qquad
 \gt(\widetilde\nu)=-\gamma(F)\gamma(N)=\gamma(N)\gamma(F)
 \quad\text{on }\partial\Sigma.
\]
Writing $\widetilde P_\pm=\frac{1}{2}(\Id\pm i\gt(\widetilde\nu))$,
we obtain from \eqref{eq:ambient-transport}
\begin{equation}\label{eq:MIT-transport}
 \gt(\widetilde\nu)\mathscr I=-\mathscr I\gs(\nu),\qquad
 \widetilde P_\pm\mathscr I=\mathscr I P_\mp.
\end{equation}
Applying the same MIT theory on $\widetilde\Sigma$ gives
\eqref{eq:complementary-adjoint}, \eqref{eq:MIT-estimate}, and boundary
regularity for $\Dt_\pm$ with $\widetilde P_\pm\widetilde\varphi=0$.
By \eqref{eq:measures}, Green's formula~\eqref{eq:Green}
on $\widetilde\Sigma$ reads
\begin{equation}\label{eq:Green-Gauss}
 \int_\Sigma k^2\bigl(\ip{\Dt\widetilde\varphi}{\widetilde\psi}
               -\ip{\widetilde\varphi}{\Dt\widetilde\psi}\bigr)\dd
 =\int_{\partial\Sigma}k
       \ip{\gt(\widetilde\nu)\widetilde\varphi}{\widetilde\psi}\ds.
\end{equation}

\begin{proposition}\label{prop:Dirac-comparison}
Suppose $\Sigma$ is an annulus. For every $\varphi\in C^\infty(\Sp\Sigma)$,
\begin{equation}\label{eq:Dirac-squares}
 k^2\bigl((\Dt)^2-\Id\bigr)\widetilde\varphi
                       =\mathscr I\bigl((\Ds)^2\varphi\bigr).
\end{equation}
If $\varphi\in H^1(\Sp\Sigma)$ satisfies either MIT boundary
condition, then
\begin{equation}\label{eq:transfer}
 \int_\Sigma|\Ds\varphi|^2\dd
       -\int_{\partial\Sigma}|\varphi|^2\ds
 =\int_\Sigma k^2\bigl(|\Dt\widetilde\varphi|^2
                            -|\widetilde\varphi|^2\bigr)\dd.
\end{equation}
\end{proposition}

\begin{proof}
The Gauss curvatures of $\Sigma$ and $\widetilde\Sigma$ are $-k^2$
and $1$, respectively. The Schr\"odinger--Lichnerowicz
formula~\cite{Lichnerowicz} (see also~\cite[Eq.~(12)]{HijaziMontielZhang})
gives
\begin{equation}\label{eq:Lichnerowicz}
 (\Ds)^2=(\ns)^*\ns-\frac{k^2}{2}\Id,
 \qquad
 (\Dt)^2=(\nt)^*\nt+\frac{1}{2}\Id.
\end{equation}
Here the adjoints are formal. The first identity holds for any
$\Sigma$ as in Section~\ref{sec:preliminaries}. The factor $k^{-2}$ in the metric on one-forms
cancels the area factor $k^2$ in \eqref{eq:measures}. For any smooth spinor
$\psi$ supported in the interior, \eqref{eq:Gauss-identification} and
integration by parts give
\begin{align*}
 \int_\Sigma k^2\ip{(\nt)^*\nt\widetilde\varphi}{\widetilde\psi}\dd
 &=\int_\Sigma k^2
      \ip{\nt\widetilde\varphi}{\nt\widetilde\psi}_{\widetilde g}\dd\\
 &=\int_\Sigma\ip{\ns\varphi}{\ns\psi}_{g^\Sigma}\dd
  =\int_\Sigma\ip{(\ns)^*\ns\varphi}{\psi}\dd.
\end{align*}
Since $\psi$ is arbitrary and $\mathscr I$ is unitary,
\eqref{eq:Lichnerowicz} gives
\[
 k^2\bigl((\Dt)^2-\frac{1}{2}\Id\bigr)\widetilde\varphi
 =\mathscr I\bigl((\Ds)^2\varphi+\frac{k^2}{2}\varphi\bigr).
\]
This proves \eqref{eq:Dirac-squares} in the interior and hence, by continuity, on $\Sigma$.

For \eqref{eq:transfer}, we compare the boundary terms in
Green's formulas~\eqref{eq:Green} and~\eqref{eq:Green-Gauss}.
In the frame $(\nu,\tau)$, \eqref{eq:boundary-geometry} and
\eqref{eq:Gauss-Dirac} give
\begin{align*}
 \Ds\varphi
 &=\gs(\nu)\ns_\nu\varphi+\gs(\tau)\ns_\tau\varphi,\\
 k\Dt\widetilde\varphi
 &=\mathscr I\bigl(-\gs(\nu)\ns_\nu\varphi+\gs(\tau)\ns_\tau\varphi\bigr).
\end{align*}
\begingroup
\rightskip=0pt plus 4em
By \eqref{eq:ambient-surface-product}, $\gs(\nu)\gs(\tau)=-\gamma(N)$.
Multiplying the two identities by $\gs(\nu)$ and
$\gt(\widetilde\nu)$, respectively, and using \eqref{eq:MIT-transport}, we obtain
\begin{equation}\label{eq:boundary-Dirac}
\begin{aligned}
 \gs(\nu)\Ds\varphi
    &=-\ns_\nu\varphi-\gamma(N)\ns_\tau\varphi,\\
 k\gt(\widetilde\nu)\Dt\widetilde\varphi
    &=\mathscr I\bigl(-\ns_\nu\varphi+\gamma(N)\ns_\tau\varphi\bigr).
\end{aligned}
\end{equation}
\par\endgroup

For smooth $\varphi$ satisfying either MIT condition, \eqref{eq:Green} gives
\[
 \int_\Sigma\ip{(\Ds)^2\varphi}{\varphi}\dd
 =\int_\Sigma|\Ds\varphi|^2\dd
  +\int_{\partial\Sigma}\ip{\gs(\nu)\Ds\varphi}{\varphi}\ds.
\]
Similarly, \eqref{eq:Green-Gauss} gives
\[
 \int_\Sigma k^2\ip{\bigl((\Dt)^2-\Id\bigr)\widetilde\varphi}
                              {\widetilde\varphi}\dd
 =\int_\Sigma k^2\bigl(|\Dt\widetilde\varphi|^2
                          -|\widetilde\varphi|^2\bigr)\dd
   +\int_{\partial\Sigma}k\ip{\gt(\widetilde\nu)\Dt\widetilde\varphi}
                                    {\widetilde\varphi}\ds.
\]
The left-hand sides agree by \eqref{eq:Dirac-squares} and the
unitarity of $\mathscr I$. The conormal derivatives cancel by
\eqref{eq:boundary-Dirac}, giving
\[
 k\gt(\widetilde\nu)\Dt\widetilde\varphi
   -\mathscr I\bigl(\gs(\nu)\Ds\varphi\bigr)
 =2\mathscr I\bigl(\gamma(N)\ns_\tau\varphi\bigr).
\]
Subtracting the two integral identities and using
\eqref{eq:tangential-boundary}, we obtain
\[
\begin{aligned}
 &\int_\Sigma|\Ds\varphi|^2\dd
    -\int_\Sigma k^2\bigl(|\Dt\widetilde\varphi|^2
                              -|\widetilde\varphi|^2\bigr)\dd\\
 &\quad=\int_{\partial\Sigma}\ip{k\gt(\widetilde\nu)\Dt\widetilde\varphi
            -\mathscr I\bigl(\gs(\nu)\Ds\varphi\bigr)}{\widetilde\varphi}\ds\\
 &\quad=2\int_{\partial\Sigma}\ip{\gamma(N)\ns_\tau\varphi}{\varphi}\ds
 =\int_{\partial\Sigma}|\varphi|^2\ds.
\end{aligned}
\]
Since $k$ is smooth and positive, $\mathscr I$ identifies the two
$H^1$ spaces with equivalent norms. Density and trace continuity
extend \eqref{eq:transfer} to both MIT domains.
\end{proof}

\subsection{The Dirichlet energies of the coefficients}

To apply \eqref{eq:Steklov}, we express the Dirichlet energies of the
coefficients in \eqref{eq:common-coefficients} in terms of $\Dt$.
We extend $\grad$ and $\Delt$ complex linearly and use the
Hermitian extension of $g^\Sigma$,
\[
 g^\Sigma(\grad f,\grad h)=\sum_j e_j(f)\overline{e_j(h)}.
\]

\goodbreak
\begin{proposition}\label{prop:Killing-integration}
Let $\Sigma$ be an annulus and $\varphi\in C^\infty(\Sp\Sigma)$.
For $\varepsilon=\pm1$, the coefficients in
\eqref{eq:Killing-coefficients} satisfy
\begin{equation}\label{eq:killing-coordinate-laplacian}
 \Delt f_a^\varepsilon
 =k^2\ip{\Dt(\Dt+\varepsilon\Id)\widetilde\varphi}
              {\widetilde\chi_a^\varepsilon}.
\end{equation}
\nopagebreak
Moreover,
\begin{equation}\label{eq:Killing-integral}
 \sum_a\int_\Sigma|\grad f_a^\varepsilon|^2\dd
 =\int_\Sigma k^2\left(
    \left|\Dt\widetilde\varphi+\frac{\varepsilon}{2}\widetilde\varphi\right|^2
    -\frac{1}{4}|\widetilde\varphi|^2\right)\dd
 +\int_{\partial\Sigma}
       \ip{\gamma(N)\ns_\tau\varphi}{\varphi}\ds.
\end{equation}
\end{proposition}

\begin{proof}
By \eqref{eq:common-coefficients},
$f_a^\varepsilon=\ip{\widetilde\varphi}{\widetilde\chi_a^\varepsilon}$.
In dimension two, $\widetilde g=k^2g^\Sigma$ gives
$\Delt f=k^2\Delta^{\widetilde\Sigma}f$. Applying
\eqref{eq:clifford-leibniz} twice in a local orthonormal frame
$(\widetilde e_1,\widetilde e_2)$ geodesic at the point in question gives
\begin{align*}
 \Delta^{\widetilde\Sigma}f_a^\varepsilon
 &=\ip{(\nt)^*\nt\widetilde\varphi}{\widetilde\chi_a^\varepsilon}
   +\ip{\widetilde\varphi}{(\nt)^*\nt\widetilde\chi_a^\varepsilon}\\
 &\quad{}-2\sum_j\ip{\nt_{\widetilde e_j}\widetilde\varphi}
                    {\nt_{\widetilde e_j}\widetilde\chi_a^\varepsilon}.
\end{align*}
By \eqref{eq:Killing-along-N} and \eqref{eq:Lichnerowicz},
\[
 (\nt)^*\nt\widetilde\chi_a^\varepsilon
 =\bigl((\Dt)^2-\frac{1}{2}\Id\bigr)\widetilde\chi_a^\varepsilon
 =\frac{1}{2}\widetilde\chi_a^\varepsilon.
\]
Thus the first two terms sum to
$\ip{(\Dt)^2\widetilde\varphi}{\widetilde\chi_a^\varepsilon}$.
For the last term, \eqref{eq:Killing-along-N} and
\eqref{eq:Euclidean-intertwining} give
\[
 -\varepsilon\sum_j
   \ip{\nt_{\widetilde e_j}\widetilde\varphi}
      {\gt(\widetilde e_j)\widetilde\chi_a^\varepsilon}
 =\varepsilon\ip{\Dt\widetilde\varphi}{\widetilde\chi_a^\varepsilon}.
\]
Combining the three terms, we obtain
\[
 \Delta^{\widetilde\Sigma}f_a^\varepsilon
 =\ip{\bigl((\Dt)^2+\varepsilon\Dt\bigr)\widetilde\varphi}
          {\widetilde\chi_a^\varepsilon}.
\]
Multiplication by $k^2$ gives \eqref{eq:killing-coordinate-laplacian}.

To prove \eqref{eq:Killing-integral}, we start with the scalar Green identity
\[
 \sum_a\int_\Sigma|\grad f_a^\varepsilon|^2\dd
 =\sum_a\int_\Sigma(\Delt f_a^\varepsilon)\overline{f_a^\varepsilon}\dd
  +\int_{\partial\Sigma}\sum_a(\partial_\nu f_a^\varepsilon)
                         \overline{f_a^\varepsilon}\ds.
\]
For the interior term, put
$\widetilde\psi=\Dt\widetilde\varphi+\frac{\varepsilon}{2}\widetilde\varphi$. Then
\[
 \Dt(\Dt+\varepsilon\Id)\widetilde\varphi
 =\left(\Dt+\frac{\varepsilon}{2}\Id\right)\widetilde\psi
       -\frac{1}{4}\widetilde\varphi.
\]
Summing \eqref{eq:killing-coordinate-laplacian} against
$\overline{f_a^\varepsilon}$ and using \eqref{eq:common-coefficients}
and Green's formula~\eqref{eq:Green-Gauss}, we obtain
\begin{align*}
 \sum_a\int_\Sigma(\Delt f_a^\varepsilon)\overline{f_a^\varepsilon}\dd
 &=\int_\Sigma k^2\left(
    \ip{\Bigl(\Dt+\frac{\varepsilon}{2}\Id\Bigr)\widetilde\psi}
       {\widetilde\varphi}-\frac{1}{4}|\widetilde\varphi|^2\right)\dd\\
 &=\int_\Sigma k^2\left(|\widetilde\psi|^2
                   -\frac{1}{4}|\widetilde\varphi|^2\right)\dd
   +\int_{\partial\Sigma}
      k\ip{\gt(\widetilde\nu)\widetilde\psi}{\widetilde\varphi}\ds.
\end{align*}
For the boundary terms, we differentiate \eqref{eq:common-coefficients}
along $\nu=k\widetilde\nu$. By \eqref{eq:Killing-along-N},
\[
 \sum_a(\partial_\nu f_a^\varepsilon)\widetilde\chi_a^\varepsilon
 =\nt_\nu\widetilde\varphi
     -\frac{\varepsilon k}{2}\gt(\widetilde\nu)\widetilde\varphi.
\]
The term involving $\varepsilon$ cancels when we add
$k\gt(\widetilde\nu)\widetilde\psi$. By \eqref{eq:Gauss-identification}
and \eqref{eq:boundary-Dirac},
\begin{align*}
 \sum_a(\partial_\nu f_a^\varepsilon)\overline{f_a^\varepsilon}
   +k\ip{\gt(\widetilde\nu)\widetilde\psi}{\widetilde\varphi}
 &=\ip{\nt_\nu\widetilde\varphi+
        k\gt(\widetilde\nu)\Dt\widetilde\varphi}{\widetilde\varphi}\\
 &=\ip{\ns_\nu\varphi-\ns_\nu\varphi+\gamma(N)\ns_\tau\varphi}{\varphi}
       =\ip{\gamma(N)\ns_\tau\varphi}{\varphi}.
\end{align*}
This proves \eqref{eq:Killing-integral}.
\end{proof}

\goodbreak
\subsection{A real orthonormal frame}

To prove Theorem~\ref{thm:MIT-to-Steklov} in any genus, we decompose
a spinor into two real functions and a tangent field.\par\nobreak
\begin{lemma}\label{lem:real-spinor-decomposition}
Let $\xi$ be the restriction of a parallel unit spinor on $\R^3$.
For any local positive orthonormal frame $(e_1,e_2)$, the spinors
\[
 \xi,\qquad \gamma(N)\xi,\qquad \gs(e_1)\xi,\qquad \gs(e_2)\xi
\]
form a real orthonormal basis of each spinor fiber with respect to
$\re\ip{\cdot}{\cdot}$. Every smooth spinor $\psi$ on $\Sigma$
has a unique expression
\begin{equation}\label{eq:real-spinor-frame}
 \psi=a\xi+b\gamma(N)\xi+\gs(X)\xi,\qquad
 |\psi|^2=a^2+b^2+|X|^2,
\end{equation}
where $a,b\in C^\infty(\Sigma,\R)$ and $X$ is a smooth real
tangent field on $\Sigma$.
\end{lemma}

\begin{proof}
Since $\gs(X)=\gamma(JX)$, \eqref{eq:spinor-norm} gives
\[
 |a\xi+b\gamma(N)\xi+\gs(X)\xi|^2
 =a^2+|bN+dF(JX)|^2=a^2+b^2+|X|^2.
\]
Thus $(a,b,X)\mapsto\psi$ is a real-linear isometry between
four-dimensional fibers. It is bijective, with smooth inverse given by
\begin{align*}
 a&=\re\ip{\psi}{\xi},\qquad b=\re\ip{\psi}{\gamma(N)\xi},\\
 g^\Sigma(X,Y)&=\re\ip{\psi}{\gs(Y)\xi}\qquad(Y\in T\Sigma).\qedhere
\end{align*}
\end{proof}

\section{From the Dirac bound to the first Steklov eigenspace}
\label{sec:forms}

We may assume that $\Sigma$ is not a disk. Otherwise, Nitsche's
theorem~\cite{Nit} implies that $F$ maps $\Sigma$ isometrically onto
an equatorial disk, so $\sigma_1=1$ and the coordinate functions
of $F$ span the first eigenspace. In the remaining case, $A\not\equiv0$.

By Lemmas~\ref{lem:parallel-spinors} and~\ref{lem:DN-harmonic-characterization},
$\lambda_1(\mathcal T^\Sigma)=1$ if and only if
\begin{equation}\label{eq:harmonic-trace}
 \frac{1}{2}\int_{\partial\Sigma}|\psi|^2\ds
 \geq\int_\Sigma|\psi|^2\dd
\end{equation}
for every smooth harmonic spinor $\psi$ on $\Sigma$, without a boundary
condition. We shall set one real component of the trace to zero and
prescribe another using a first Steklov eigenfunction.

\subsection{The action of the surface Dirac operator}

Let $\xi$ be as in Lemma~\ref{lem:real-spinor-decomposition} and
write \mbox{$\psi=a\xi+b\gamma(N)\xi+\gs(X)\xi$} as in
\eqref{eq:real-spinor-frame}. We claim that
\begin{equation}\label{eq:spinor-expansion}
 \Ds\psi=-(\Div X)\xi+(\Div(JX))\gamma(N)\xi
          +\gs(\grad a+J\grad b+AX)\xi.
\end{equation}
By \eqref{eq:surface-frame-connections}, both $\xi$ and $\gamma(N)\xi$ are harmonic.
Using $\gs(Y)\gamma(N)=-\gamma(Y)=\gs(JY)$
from \eqref{eq:Euclidean-intertwining}, we obtain
\[
 \Ds(a\xi+b\gamma(N)\xi)
 =\gs(\grad a)\xi+\gs(\grad b)\gamma(N)\xi
 =\gs(\grad a+J\grad b)\xi.
\]
By \eqref{eq:Euclidean-intertwining}, \eqref{eq:clifford-leibniz}, and
$\ns_X\xi=-\frac{1}{2}\gs(AX)\xi$ from \eqref{eq:surface-frame-connections},
\begin{align*}
 \Ds(\gs(X)\xi)
 &=\sum_j\gs(e_j)\gs(\ns_{e_j}X)\xi
   -\gs(X)\Ds\xi-2\ns_X\xi\\
 &=\sum_j\gs(e_j)\gs(\ns_{e_j}X)\xi+\gs(AX)\xi.
\end{align*}
Using \eqref{eq:ambient-surface-product} and $\ns J=0$, we obtain
\begin{align*}
 \sum_j\gs(e_j)\gs(\ns_{e_j}X)
 &=-(\Div X)\Id-\sum_j g^\Sigma(Je_j,\ns_{e_j}X)\gamma(N)\\
 &=-(\Div X)\Id+(\Div(JX))\gamma(N).
\end{align*}
This proves \eqref{eq:spinor-expansion}. By uniqueness in
Lemma~\ref{lem:real-spinor-decomposition}, $\psi$ is harmonic
if and only if
\begin{equation}\label{eq:harmonic-components}
 \Div X=\Div(JX)=0,\qquad \grad a+J\grad b=-AX.
\end{equation}

\subsection{An integral identity}

We use $|F|^2$ to eliminate $a$ from \eqref{eq:harmonic-trace}.

\begin{proposition}\label{prop:integration}
Let $\psi=a\xi+b\gamma(N)\xi+\gs(X)\xi$ be a smooth harmonic
spinor on~$\Sigma$.~Then
\begin{equation}\label{eq:integration}
 \frac{1}{2}\int_{\partial\Sigma}|\psi|^2\ds
       -\int_\Sigma|\psi|^2\dd
 =\int_{\partial\Sigma}\bigl(b^2+g^\Sigma(X,\nu)^2\bigr)\ds
       -\int_\Sigma\bigl(|X|^2+2b^2\bigr)\dd.
\end{equation}
\end{proposition}

\begin{proof}
By \eqref{eq:coordinates}, $\Delt |F|^2=-4$ and $\partial_\nu |F|^2=2$.
For $h\in C^\infty(\Sigma,\R)$, the scalar Green identity and
\eqref{eq:support} give
\begin{equation}\label{eq:harmonic-integration-start}
 \frac{1}{2}\int_{\partial\Sigma}h\ds-\int_\Sigma h\dd
 =\frac{1}{4}\int_\Sigma g^\Sigma(\grad |F|^2,\grad h)\dd
 =\frac{1}{2}\int_\Sigma\ip{F}{dF(\grad h)}\dd.
\end{equation}
We take $h=|\psi|^2-2b^2=(a^2-b^2)+|X|^2$ to cancel the terms involving
$\mathrm{II}(X,X)$.

By \eqref{eq:harmonic-components} and $JA=-AJ$,
\[
 \grad a=-J\grad b-AX,\qquad
 \grad b=J\grad a-AJX.
\]
Thus, setting $Z=aX-bJX$, we obtain
\begin{align*}
 a\grad a-b\grad b&=-aJ\grad b-bJ\grad a-aAX+bAJX\\
 &=-J\grad(ab)-AZ,\\
 \Div Z&=X(a)-(JX)(b)
 =g^\Sigma(\grad a+J\grad b,X)=-\mathrm{II}(X,X).
\end{align*}
Since $\Div(J\grad(ab))=0$ and $|F|^2=1$ on $\partial\Sigma$,
\[
 \int_\Sigma\ip{F}{dF(J\grad(ab))}\dd
 =\frac{1}{2}\int_\Sigma g^\Sigma(\grad(|F|^2-1),J\grad(ab))\dd=0.
\]
Using \eqref{eq:support} and $\ip{F}{N}=0$ on $\partial\Sigma$ gives
\begin{align*}
 \frac{1}{2}\int_\Sigma\ip{F}{dF(\grad(a^2-b^2))}\dd
 &=-\int_\Sigma\ip{F}{dF(AZ)}\dd
   =\int_\Sigma g^\Sigma(\grad\ip{F}{N},Z)\dd\\
 &=-\int_\Sigma\ip{F}{N}\Div Z\dd
   =\int_\Sigma\ip{F}{N}\mathrm{II}(X,X)\dd.
\end{align*}

For $X^\flat=g^\Sigma(X,\cdot)$, \eqref{eq:harmonic-components}
gives $dX^\flat(e_1,e_2)=-\Div(JX)=0$. Hence
\[
 \frac{1}{2} Y(|X|^2)=g^\Sigma(\ns_YX,X)=g^\Sigma(\ns_XX,Y).
\]
Since $\Div X=0$, the Gauss formula yields
\begin{align*}
 \frac{1}{2}\ip{F}{dF(\grad |X|^2)}
 &=\ip{F}{dF(\ns_XX)}\\
 &=X\ip{F}{dF(X)}-|X|^2-\ip{F}{N}\mathrm{II}(X,X)\\
 &=\Div\bigl(\ip{F}{dF(X)}X\bigr)-|X|^2-\ip{F}{N}\mathrm{II}(X,X).
\end{align*}
On $\partial\Sigma$ we have $F=dF(\nu)$. Integrating, we find
\[
 \frac{1}{2}\int_\Sigma\ip{F}{dF(\grad |X|^2)}\dd
 =\int_{\partial\Sigma}g^\Sigma(X,\nu)^2\ds-\int_\Sigma|X|^2\dd
 -\int_\Sigma\ip{F}{N}\mathrm{II}(X,X)\dd.
\]
The two curvature terms cancel. Thus \eqref{eq:harmonic-integration-start}
becomes
\[
 \frac{1}{2}\int_{\partial\Sigma}(|\psi|^2-2b^2)\ds
 -\int_\Sigma(|\psi|^2-2b^2)\dd
 =\int_{\partial\Sigma}g^\Sigma(X,\nu)^2\ds-\int_\Sigma|X|^2\dd,
\]
which is \eqref{eq:integration}.
\end{proof}

\subsection{The Hodge decomposition and prescribed boundary data}

If $b=0$ on $\partial\Sigma$, only $g^\Sigma(X,\nu)$ enters the boundary
term on the right of \eqref{eq:integration}. This component and the
divergence equations in \eqref{eq:harmonic-components} determine $X$
modulo the space of Neumann harmonic fields
\[
 \mathcal H=\bigl\{H\in C^\infty(T\Sigma)\mid H\text{ is real},\
 \Div H=\Div(JH)=0\text{ in }\Sigma,\,
 g^\Sigma(H,\nu)=0\text{ on }\partial\Sigma\bigr\}.
\]
By Ros~\cite[Lemma~1]{Ros}, $H\mapsto[H^\flat]$ identifies $\mathcal H$
with $H^1_{\mathrm{dR}}(\Sigma;\R)$. Let $g$ be the genus of $\Sigma$ and $r$ the
number of boundary components. Since $\Sigma$ is not a disk,
\[
 m:=\dim_{\R}\mathcal H=b_1(\Sigma)=1-\chi(\Sigma)=2g+r-1\geq1.
\]
Let $\Pi$ be the $L^2$-orthogonal projection onto $\mathcal H$.
We use the following form of the \mbox{Hodge--Morrey--Friedrichs}
decomposition~\cite[Sec.~2.4]{Schwarz}.
For each smooth real tangent field~$W$, there are unique
$a,b\in C^\infty(\Sigma,\R)$ giving the $L^2$-orthogonal decomposition
\begin{equation}\label{eq:Hodge-field-decomposition}
 W=\grad a+J\grad b+\Pi W,\qquad
 \int_\Sigma a\dd=0,\qquad b|_{\partial\Sigma}=0.
\end{equation}

\begin{proof}[Proof of \eqref{eq:Hodge-field-decomposition}]
Let $a,b$ solve
\[
\begin{alignedat}{4}
 \Delt a&=-\Div W &\quad&\text{in }\Sigma,\qquad
 &\partial_\nu a&=g^\Sigma(W,\nu) &\quad&\text{on }\partial\Sigma,\\
 \Delt b&=\Div(JW) &&\text{in }\Sigma,
 &b&=0 &&\text{on }\partial\Sigma,
\end{alignedat}
\]
with $\int_\Sigma a\dd=0$. The divergence theorem ensures compatibility
of the Neumann problem. Set $H=W-\grad a-J\grad b$. Since
$\Div(J\grad u)=0$,
\[
 \Div H=\Div W+\Delt a=0,\qquad
 \Div(JH)=\Div(JW)-\Delt b=0.
\]
On $\partial\Sigma$, $g^\Sigma(J\grad b,\nu)=-\partial_\tau b=0$,
so $g^\Sigma(H,\nu)=0$. Thus $H\in\mathcal H$.

For $L\in\mathcal H$ and $Y\in\{L,J\grad b\}$, integration by parts gives
\begin{align*}
 \int_\Sigma g^\Sigma(\grad a,Y)\dd
 &=\int_{\partial\Sigma}a\,g^\Sigma(Y,\nu)\ds-\int_\Sigma a\Div Y\dd=0,\\
 \int_\Sigma g^\Sigma(J\grad b,L)\dd
 &=\int_\Sigma b\Div(JL)\dd-\int_{\partial\Sigma}b\,g^\Sigma(JL,\nu)\ds=0.
\end{align*}
Hence $H=\Pi W$. Orthogonality and the normalizations of $a,b$
give uniqueness.
\end{proof}

By \eqref{eq:Hodge-field-decomposition}, the last equation in
\eqref{eq:harmonic-components} is solvable for $a,b$ with these
normalizations precisely when $\Pi(AX)=0$. To impose this condition,
fix an $L^2$-orthonormal basis $H_1,\ldots,H_m$ of $\mathcal H$.
In this basis the map $H\mapsto\Pi(AH)$ has the real symmetric matrix
$M=(M_{\alpha\beta})$ with entries
\[
 M_{\alpha\beta}=\int_\Sigma g^\Sigma(AH_\beta,H_\alpha)\dd
 =\int_\Sigma g^\Sigma(H_\beta,AH_\alpha)\dd=M_{\beta\alpha},
 \qquad 1\leq\alpha,\beta\leq m.
\]

\begin{lemma}\label{lem:harmonic-nondegeneracy}
If \eqref{eq:harmonic-trace} holds, then $M$ is invertible.
\end{lemma}

\begin{proof}
Suppose $t\in\R^m$ satisfies $Mt=0$ and set
$H=\sum_{\beta=1}^m t_\beta H_\beta$. Then
\[
 \int_\Sigma g^\Sigma(AH,H_\alpha)\dd
 =\sum_{\beta=1}^m M_{\alpha\beta}t_\beta=0,\qquad 1\leq\alpha\leq m.
\]
Thus $\Pi(AH)=0$. By \eqref{eq:Hodge-field-decomposition}, write
$-AH=\grad a+J\grad b$ with $b=0$ on $\partial\Sigma$.
Since $H\in\mathcal H$, the spinor
$\psi=a\xi+b\gamma(N)\xi+\gs(H)\xi$ is harmonic by
\eqref{eq:harmonic-components}. Both $b$ and $g^\Sigma(H,\nu)$ vanish
on $\partial\Sigma$, so \eqref{eq:harmonic-trace} and \eqref{eq:integration} give
\[
 0\leq\frac{1}{2}\int_{\partial\Sigma}|\psi|^2\ds
   -\int_\Sigma|\psi|^2\dd
 =-\int_\Sigma\bigl(|H|^2+2b^2\bigr)\dd.
\]
Hence $H=0$ and $t=0$. Thus $M$ is invertible and $H\mapsto\Pi(AH)$ is an isomorphism.
\end{proof}

\begin{proposition}\label{prop:harmonic-boundary-data}
Assume \eqref{eq:harmonic-trace}. For each
$h\in C^\infty(\partial\Sigma,\R)$ with
$\int_{\partial\Sigma}h\ds=0$, there are unique
$a,b\in C^\infty(\Sigma,\R)$ and $X\in C^\infty(T\Sigma)$
satisfying \eqref{eq:harmonic-components} and
\begin{equation}\label{eq:prescribed-harmonic-boundary}
 b=0,\quad g^\Sigma(X,\nu)=h\quad\text{on }\partial\Sigma,
 \qquad \int_\Sigma a\dd=0.
\end{equation}
\end{proposition}

\begin{proof}
Since $h$ has zero mean, the Neumann problem $\Delt v=0$,
$\partial_\nu v=h$ determines $\grad v$ uniquely. The divergence
equations in \eqref{eq:harmonic-components} and the conormal condition
are equivalent to $X-\grad v\in\mathcal H$. Imposing
$\Pi(AX)=0$ in the chosen basis gives
\[
 X=\grad v+\sum_{\beta=1}^m t_\beta H_\beta,\qquad
 \sum_{\beta=1}^m M_{\alpha\beta}t_\beta
 =-\int_\Sigma g^\Sigma(A\grad v,H_\alpha)\dd,\quad 1\leq\alpha\leq m.
\]
By Lemma~\ref{lem:harmonic-nondegeneracy}, this system determines $t$
and hence $X$ uniquely. Applying \eqref{eq:Hodge-field-decomposition}
to $-AX$ gives the unique normalized pair $(a,b)$.
\end{proof}

\setlength{\jot}{4pt}
\setlength{\abovedisplayskip}{6.5pt plus 2pt minus 1.5pt}
\setlength{\belowdisplayskip}{\abovedisplayskip}
\setlength{\abovedisplayshortskip}{2.5pt plus 1.5pt minus 1pt}
\setlength{\belowdisplayshortskip}{4pt plus 1.5pt minus 1pt}
\subsection{The first Steklov eigenspace}

\begin{proof}[Proof of Theorem~\ref{thm:MIT-to-Steklov}]
Assume $\lambda_1(\mathcal T^\Sigma)=1$, so that
\eqref{eq:harmonic-trace} holds. Let $f$ be any nonzero real first
Steklov eigenfunction. Since $\partial_\nu f=\sigma_1f$ has zero
boundary mean, Proposition~\ref{prop:harmonic-boundary-data} gives
a harmonic spinor $\psi=a\xi+b\gamma(N)\xi+\gs(X)\xi$ with
\[
 b=0,\qquad g^\Sigma(X,\nu)=\sigma_1f\quad\text{on }\partial\Sigma.
\]
Taking $v=f$ in this construction gives $X-\grad f=\sum_{\beta=1}^m t_\beta H_\beta\in\mathcal H$.
By orthogonality in
\eqref{eq:Hodge-field-decomposition} and the scalar Green identity,
\begin{align*}
 \int_\Sigma |X|^2\dd
 &=\int_\Sigma|\grad f|^2\dd+\sum_{\beta=1}^m t_\beta^2\\
 &=\sigma_1\int_{\partial\Sigma}f^2\ds
    +\int_\Sigma|X-\grad f|^2\dd.
\end{align*}
Substituting this identity and \eqref{eq:prescribed-harmonic-boundary}
into \eqref{eq:integration} and using \eqref{eq:harmonic-trace}, we obtain
\begin{equation}\label{eq:conclusion}
 \begin{aligned}
 0&\leq\frac{1}{2}\int_{\partial\Sigma}|\psi|^2\ds
       -\int_\Sigma|\psi|^2\dd\\
  &=\sigma_1^2\int_{\partial\Sigma}f^2\ds
       -\int_\Sigma\bigl(|X|^2+2b^2\bigr)\dd\\
  &=\sigma_1(\sigma_1-1)\int_{\partial\Sigma}f^2\ds
       -\int_\Sigma\bigl(|X-\grad f|^2+2b^2\bigr)\dd.
 \end{aligned}
\end{equation}
By \eqref{eq:coordinates}, $\sigma_1\leq1$. Since $\sigma_1>0$ and $f$ has
nonzero trace, \eqref{eq:conclusion} forces
\[
 \sigma_1=1,\qquad X=\grad f,\qquad b=0\quad\text{on }\Sigma.
\]

It remains to show that $f=\ip{F}{c}$ for some $c\in\R^3$.
By \eqref{eq:harmonic-components}, $\grad a=-A\grad f$, so
$Y(a)=-\mathrm{II}(Y,\grad f)$ for every tangent field $Y$.
Set $V=dF(\grad f)+aN$. The Gauss and Weingarten formulas give
\begin{align*}
 \nabla_YV
 &=dF(\ns_Y\grad f-aAY)
      +\bigl(\mathrm{II}(Y,\grad f)+Y(a)\bigr)N\\
 &=dF(BY),\qquad BY=\ns_Y\grad f-aAY.
\end{align*}
The endomorphism $B$ is symmetric and $\tr B=-\Delt f-a\tr A=0$.

Since $F(\Sigma)$ is nonplanar, there is a nonempty connected open
set $U$ in the interior where $k>0$. We show that $B=\rho A$ on $U$
for some constant $\rho$, so that $V+\rho N$ is parallel there.
For tangent fields $Y,W$ on $U$,
\[
 \nabla_Y(dF(BW))
 =dF\bigl((\ns_YB)W+B\ns_YW\bigr)+\mathrm{II}(Y,BW)N.
\]
By flatness of $\nabla$ and $\ns_YW-\ns_WY=[Y,W]$, we obtain
\begin{align*}
 0&=\nabla_Y\nabla_W V-\nabla_W\nabla_Y V-\nabla_{[Y,W]}V\\
  &=dF\bigl((\ns_YB)W-(\ns_WB)Y\bigr)
     +\bigl(\mathrm{II}(Y,BW)-\mathrm{II}(W,BY)\bigr)N.
\end{align*}
The tangential and normal components give, respectively,
\[
 (\ns_YB)W=(\ns_WB)Y,\qquad
 g^\Sigma(AY,BW)=g^\Sigma(AW,BY).
\]
In a principal frame with $Ae_1=ke_1$ and $Ae_2=-ke_2$, the second
identity gives
\[
 k\,g^\Sigma(e_1,Be_2)=-k\,g^\Sigma(e_2,Be_1).
\]
Since $B$ is symmetric and $k>0$, $B$ is diagonal in this basis.
As $\tr B=0$, it follows that
\[
 B=\rho A,\qquad \rho=\frac{\tr(AB)}{2k^2}\quad\text{on }U.
\]
Thus $\rho$ is smooth. Applying the Codazzi equations for $B$ and $A$
in this frame, we obtain
\begin{align*}
 0&=(\ns_{e_1}B)e_2-(\ns_{e_2}B)e_1\\
  &=e_1(\rho)Ae_2-e_2(\rho)Ae_1
       +\rho\bigl((\ns_{e_1}A)e_2-(\ns_{e_2}A)e_1\bigr)\\
  &=-k\bigl(e_1(\rho)e_2+e_2(\rho)e_1\bigr).
\end{align*}
Hence $d\rho=0$ on $U$. Setting $c=V+\rho N$, we find
\begin{align*}
 \nabla_Yc&=dF(BY)-\rho\,dF(AY)=0,\\
 Y\ip{F}{c}&=\ip{dF(Y)}{c}=g^\Sigma(Y,\grad f)=Y(f).
\end{align*}
Since $U$ is connected, $c$ and $f-\ip{F}{c}$ are constant on $U$.
The latter is harmonic by \eqref{eq:coordinates}, hence constant on
$\Sigma$ by unique continuation. The Steklov condition with $\sigma_1=1$
gives \mbox{$f-\ip{F}{c}=\partial_\nu(f-\ip{F}{c})=0$} on $\partial\Sigma$,
so $f=\ip{F}{c}$ on $\Sigma$. The reverse inclusion in
\eqref{eq:first-eigenspace} follows from \eqref{eq:coordinates}.
Since $F(\Sigma)$ is nonplanar, the three coordinate functions of $F$
are \mbox{linearly independent}.
\end{proof}

\setlength{\jot}{4.25pt}
\setlength{\abovedisplayskip}{7pt plus 2pt minus 1.5pt}
\setlength{\belowdisplayskip}{\abovedisplayskip}
\setlength{\abovedisplayshortskip}{3pt plus 1.5pt minus 1pt}
\setlength{\belowdisplayshortskip}{4.5pt plus 1.5pt minus 1pt}
\setlength{\parskip}{0.75pt plus 0.5pt}
\section{The Dirac estimate for free boundary minimal annuli}
\label{sec:boundary}

Let $\Sigma$ be an annulus oriented as in Lemma~\ref{lem:Hopf}.
We use the bundle map \eqref{eq:spinor-isomorphism}. The unit tangent
$\tau=J\nu$ and the length element~$ds$ refer to $g^\Sigma$.\par\nobreak
\begin{proposition}[The annular Dirac estimate]\label{prop:MIT}
Suppose that $\sigma_1\geq\frac{1}{2}$. For every \mbox{$\varphi\in H^1(\Sp\Sigma)$}
satisfying $P_+\varphi=0$ on $\partial\Sigma$, we have
\begin{equation}\label{eq:Gauss-estimate}
 \int_\Sigma k^2|\Dt\widetilde\varphi|^2\dd
 \geq\int_\Sigma k^2|\widetilde\varphi|^2\dd.
\end{equation}
Consequently,
\begin{equation}\label{eq:MIT-inequality}
 \int_\Sigma|\Ds\varphi|^2\dd
 \geq\int_{\partial\Sigma}|\varphi|^2\ds.
\end{equation}
In particular, $\lambda_1(\mathcal T^\Sigma)=1$.
\end{proposition}

\begin{proof}
Let $\mathcal V=\operatorname{Dom}(\Dt_-)$. By \eqref{eq:MIT-transport},
$\mathscr I$ maps $\operatorname{Dom}(\Ds_+)$ onto $\mathcal V$.
Define $\lambda\geq0$ by
\[
 \lambda^2=\inf_{0\ne\widetilde\eta\in\mathcal V}
       \frac{\int_\Sigma k^2|\Dt\widetilde\eta|^2\dd}
            {\int_\Sigma k^2|\widetilde\eta|^2\dd}.
\]
By \eqref{eq:MIT-estimate} on $\widetilde\Sigma$ and the compact embedding
$H^1\hookrightarrow L^2$, the infimum is positive and attained.
Choose a minimizer $\widetilde\varphi\in\mathcal V$ of unit
$L^2(\widetilde\Sigma)$ norm.

Set $\widetilde\psi=\Dt\widetilde\varphi$. Varying the quotient
in the directions $\widetilde\eta$ and $i\widetilde\eta$ gives
\[
 \int_\Sigma k^2\ip{\Dt\widetilde\eta}{\widetilde\psi}\dd
 =\lambda^2\int_\Sigma k^2\ip{\widetilde\eta}{\widetilde\varphi}\dd
 \qquad(\widetilde\eta\in\mathcal V).
\]
Thus $\widetilde\psi\in\operatorname{Dom}((\Dt_-)^*)=\operatorname{Dom}(\Dt_+)$
by \eqref{eq:complementary-adjoint}, and we obtain
\begin{equation}\label{eq:minimum-system}
\begin{alignedat}{3}
 \Dt\widetilde\varphi&=\widetilde\psi,
 &\qquad \Dt\widetilde\psi&=\lambda^2\widetilde\varphi
 &\qquad &\text{in }\widetilde\Sigma,\\
 \widetilde P_-\widetilde\varphi&=0,
 &\qquad \widetilde P_+\widetilde\psi&=0
 &\qquad &\text{on }\partial\Sigma.
\end{alignedat}
\end{equation}
Both spinors are smooth up to the boundary by MIT regularity
(Section~\ref{subsec:MIT}).

It follows from \eqref{eq:minimum-system} that
\[
 \Dt(\lambda\widetilde\varphi\pm\widetilde\psi)
 =\pm\lambda(\lambda\widetilde\varphi\pm\widetilde\psi).
\]
To obtain the factor $\lambda(\lambda-1)$ in \eqref{eq:Killing-integral}
with $\varepsilon=1$, we seek two solutions of
$\Dt\widetilde\theta_j=-\lambda\widetilde\theta_j$.
By Proposition~\ref{prop:spin-gauss}, $\gamma(N)$ anticommutes with
$\Dt$, so we may take
\[
 \widetilde\theta_1=-\gamma(N)(\lambda\widetilde\varphi+\widetilde\psi),
 \qquad \widetilde\theta_2=\lambda\widetilde\varphi-\widetilde\psi.
\]
\begin{samepage}
Since $\gt(\widetilde\nu)=\gamma(N)\gamma(F)$ on the boundary,
the MIT conditions in \eqref{eq:minimum-system} read
\[
 i\gamma(N)\gamma(F)\widetilde\varphi=\widetilde\varphi,\qquad
 i\gamma(N)\gamma(F)\widetilde\psi=-\widetilde\psi.
\]
On $\partial\Sigma$, $i\gamma(F)$ is a self-adjoint involution
since $|F|=1$. Using $F\perp N$, we obtain
\begin{equation}\label{eq:two-spinor-boundary}
\begin{aligned}
 i\gamma(F)\widetilde\theta_1
 &=i\gamma(N)\gamma(F)(\lambda\widetilde\varphi+\widetilde\psi)
   =\lambda\widetilde\varphi-\widetilde\psi=\widetilde\theta_2,\\
 i\gamma(F)\widetilde\theta_2&=\widetilde\theta_1.
\end{aligned}
\end{equation}
\end{samepage}

In the Killing frame $(\widetilde\chi_a^+)$ of
Proposition~\ref{prop:frames}, write
$\widetilde\theta_j=\sum_a f_{ja}\widetilde\chi_a^+$. Define
\[
 \mathcal E(\eta)=\sum_a\int_\Sigma|\grad g_a|^2\dd
 \qquad\text{for }\eta=\sum_a g_a\widetilde\chi_a^+.
\]
By \eqref{eq:common-coefficients}, $\mathscr I^{-1}\widetilde\theta_j$
has the same coefficients $f_{ja}$. Applying \eqref{eq:Killing-integral}
with $\varepsilon=1$ and using \eqref{eq:ambient-transport} and
\eqref{eq:Gauss-identification}, we obtain
\[
 \mathcal E(\widetilde\theta_j)
 =\lambda(\lambda-1)\int_\Sigma k^2|\widetilde\theta_j|^2\dd
 +\int_{\partial\Sigma}
      \ip{\gamma(N)\nt_\tau\widetilde\theta_j}{\widetilde\theta_j}\ds.
\]
Here we used
\[
 \left|\Dt\widetilde\theta_j+\frac{1}{2}\widetilde\theta_j\right|^2
 -\frac{1}{4}|\widetilde\theta_j|^2
 =\left(\left(\lambda-\frac{1}{2}\right)^2-\frac{1}{4}\right)
    |\widetilde\theta_j|^2
 =\lambda(\lambda-1)|\widetilde\theta_j|^2.
\]
By \eqref{eq:MIT-transport} and \eqref{eq:minimum-system},
$\varphi=\mathscr I^{-1}\widetilde\varphi$ and
$\psi=\mathscr I^{-1}\widetilde\psi$ satisfy $P_+\varphi=P_-\psi=0$
on $\partial\Sigma$. From \eqref{eq:ambient-transport},
\eqref{eq:Gauss-identification}, and \eqref{eq:tangential-boundary},
\[
 \ip{\gamma(N)\nt_\tau\widetilde\varphi}{\widetilde\varphi}
 =\ip{\gamma(N)\ns_\tau\varphi}{\varphi}
 =\frac{1}{2}|\widetilde\varphi|^2.
\]
The same holds for $\widetilde\psi$. Since $\gamma(N)$ is unitary and
$\nt$-parallel by Proposition~\ref{prop:spin-gauss}, the factor
$-\gamma(N)$ in $\widetilde\theta_1$ leaves the integrand unchanged.
The mixed terms cancel, giving
\[
\begin{aligned}
 \sum_{j=1}^2\ip{\gamma(N)\nt_\tau\widetilde\theta_j}{\widetilde\theta_j}
 &=\sum_{s=\pm1}\ip{\gamma(N)\nt_\tau
     (\lambda\widetilde\varphi+s\widetilde\psi)}
     {\lambda\widetilde\varphi+s\widetilde\psi}\\
 &=2\lambda^2\ip{\gamma(N)\nt_\tau\widetilde\varphi}{\widetilde\varphi}
   +2\ip{\gamma(N)\nt_\tau\widetilde\psi}{\widetilde\psi}\\
 &=\lambda^2|\widetilde\varphi|^2+|\widetilde\psi|^2
  =\frac{1}{2}\bigl(|\widetilde\theta_1|^2+|\widetilde\theta_2|^2\bigr).
\end{aligned}
\]

To apply \eqref{eq:Steklov}, we must remove the boundary means of
the coefficients. We preserve \eqref{eq:two-spinor-boundary} by
subtracting from each spinor both its mean in the Killing frame and
the image of the other mean under $i\gamma(F)$.
For $(j,\ell)=(1,2)$ or $(2,1)$, set
\[
 c_j=\sum_a\left(\frac{1}{|\partial\Sigma|}
       \int_{\partial\Sigma}f_{ja}\ds\right)\widetilde\chi_a^+,\qquad
 \eta_j=\widetilde\theta_j-c_j-i\gamma(F)c_\ell.
\]
On $\partial\Sigma$, \eqref{eq:two-spinor-boundary} gives
\[
 i\gamma(F)\eta_j
 =\widetilde\theta_\ell-i\gamma(F)c_j-|F|^2c_\ell=\eta_\ell.
\]
Write $F=\sum_{r=1}^3 F_r E_r$ in the standard Euclidean frame.
The coefficients of $i\gamma(F)c_\ell$ are
\[
 h_a=\ip{i\gamma(F)c_\ell}{\widetilde\chi_a^+}
 =i\sum_{r=1}^3 F_r\ip{\gamma(E_r)c_\ell}{\widetilde\chi_a^+}.
\]
\goodbreak
Since $c_\ell$ and $\widetilde\chi_a^+$ are restrictions of
parallel Euclidean spinors along $\iota\circ N$, the factors
multiplying $F_r$ are constant. By \eqref{eq:coordinates} and
\eqref{eq:balance},
\[
 \Delt h_a=0,\qquad \partial_\nu h_a=h_a,\qquad
 \int_{\partial\Sigma}h_a\ds=0.
\]
By the definition of $c_j$, each coefficient of $\eta_j$ has zero boundary mean.
Thus $\eta_j$ and $i\gamma(F)c_\ell$ are both orthogonal to $c_j$ in
$L^2(\partial\Sigma,ds)$. Moreover,
\[
 \int_{\partial\Sigma}\ip{\eta_j}{i\gamma(F)c_\ell}\ds
 =\int_{\partial\Sigma}\ip{i\gamma(F)\eta_j}{c_\ell}\ds
 =\int_{\partial\Sigma}\ip{\eta_\ell}{c_\ell}\ds=0.
\]
Using $|F|=1$ on $\partial\Sigma$, we obtain
\[
 \int_{\partial\Sigma}|\widetilde\theta_j|^2\ds
 =\int_{\partial\Sigma}|\eta_j|^2\ds
     +|\partial\Sigma|\bigl(|c_1|^2+|c_2|^2\bigr).
\]
Writing $\eta_j=\sum_a g_a\widetilde\chi_a^+$ and integrating by
parts, we find
\[
\begin{aligned}
 \sum_a\int_\Sigma g^\Sigma(\grad g_a,\grad h_a)\dd
 &=\sum_a\int_{\partial\Sigma}g_a\overline{h_a}\ds
 =\int_{\partial\Sigma}\ip{\eta_j}{i\gamma(F)c_\ell}\ds=0,\\
 \mathcal E(i\gamma(F)c_\ell)
 &=\sum_a\int_{\partial\Sigma}|h_a|^2\ds
 =|\partial\Sigma|\,|c_\ell|^2.
\end{aligned}
\]
Since $c_j$ has constant coefficients,
$\mathcal E(\widetilde\theta_j)=\mathcal E(\eta_j)+|\partial\Sigma|\,|c_\ell|^2$. Thus
\[
 \mathcal E(\widetilde\theta_j)-\mathcal E(\eta_j)
 -\frac{1}{2}\int_{\partial\Sigma}
    \bigl(|\widetilde\theta_j|^2-|\eta_j|^2\bigr)\ds
 =\frac{|\partial\Sigma|}{2}\bigl(|c_\ell|^2-|c_j|^2\bigr).
\]
The right-hand side changes sign when $j$ and $\ell$ are interchanged.
We sum the energy identities obtained from \eqref{eq:Killing-integral},
insert the boundary term computed above, and apply \eqref{eq:Steklov}
to the real and imaginary parts of the coefficients of $\eta_j$. This gives
\begin{equation}\label{eq:first-order-integral}
\begin{aligned}
 \lambda(\lambda-1)\int_\Sigma k^2
       \bigl(|\widetilde\theta_1|^2+|\widetilde\theta_2|^2\bigr)\dd
 &=\sum_{j=1}^2\left(\mathcal E(\widetilde\theta_j)
        -\frac{1}{2}\int_{\partial\Sigma}|\widetilde\theta_j|^2\ds\right)\\
 &=\mathcal E(\eta_1)+\mathcal E(\eta_2)
       -\frac{1}{2}\int_{\partial\Sigma}
          \bigl(|\eta_1|^2+|\eta_2|^2\bigr)\ds\\
 &\geq\left(\sigma_1-\frac{1}{2}\right)
        \int_{\partial\Sigma}\bigl(|\eta_1|^2+|\eta_2|^2\bigr)\ds
 \geq0.
\end{aligned}
\end{equation}
By the normalization of $\widetilde\varphi$ and the definition of $\lambda$,
\[
 \int_\Sigma k^2\bigl(|\widetilde\theta_1|^2+|\widetilde\theta_2|^2\bigr)\dd
 =2\int_\Sigma k^2\bigl(\lambda^2|\widetilde\varphi|^2
                          +|\Dt\widetilde\varphi|^2\bigr)\dd
 =4\lambda^2>0.
\]
Thus \eqref{eq:first-order-integral} forces $\lambda\geq1$,
proving \eqref{eq:Gauss-estimate}. The transfer identity
\eqref{eq:transfer} gives \eqref{eq:MIT-inequality}, so
$\lambda_1(\mathcal T^\Sigma)\geq1$ by \eqref{eq:intro-Dirac-DN}.
Equality follows from Lemma~\ref{lem:parallel-spinors}.
\end{proof}

\section{Proof of the main theorem}\label{sec:proof}

\begin{proof}[Proof of Theorem~\ref{thm:main}]
Let $\Sigma$ be an embedded free boundary minimal annulus in $\B^3$.
The bound $\sigma_1\geq\frac{1}{2}$ of Fraser and Li~\cite[Corollary~3.2]{FL}
and Proposition~\ref{prop:MIT} give $\lambda_1(\mathcal T^\Sigma)=1$.
By Theorem~\ref{thm:MIT-to-Steklov}, the coordinate functions are
first Steklov eigenfunctions. The \mbox{rigidity} theorem of Fraser and
Schoen~\cite[Theorem~1.2]{FS} now implies that $\Sigma$ is congruent
\mbox{to the critical catenoid.}
\end{proof}

\pagebreak[3]
\appendix
\setlength{\abovedisplayskip}{9pt plus 2pt minus 1.5pt}
\setlength{\belowdisplayskip}{\abovedisplayskip}
\setlength{\abovedisplayshortskip}{5pt plus 1.5pt minus 1pt}
\setlength{\belowdisplayshortskip}{6.5pt plus 1.5pt minus 1pt}
\setlength{\jot}{5pt}
\setlength{\parskip}{2.5pt plus 1pt}
\section{The Dirichlet-to-Neumann operator and harmonic spinors}\label{app:Dirac-DN}

Since spinors in $H^1_0(\Sp\Sigma)$ satisfy both MIT conditions,
\eqref{eq:MIT-estimate} implies that the Dirac energy is coercive on this
space. Standard theory for second-order elliptic systems gives a unique
smooth solution $\varphi_\eta$ of \eqref{eq:Dirac-Dirichlet} for every
$\eta\in C^\infty(\Sp\Sigma|_{\partial\Sigma})$.

Set $E_-=\operatorname{im}P_-=\ker P_+\subset\Sp\Sigma|_{\partial\Sigma}$.
By \eqref{eq:MIT} and \eqref{eq:ambient-surface-product},
$P_-\gs(\nu)=iP_-$ and \mbox{$\gs(\nu)\gs(\tau)=-\gamma(N)$}.
For $\eta\in C^\infty(E_-)$, \eqref{eq:Dirac-DN} and
\eqref{eq:tangential-boundary} with $s=-1$ give
\begin{equation}\label{eq:Dirac-DN-normal}
\begin{aligned}
 \mathcal T^\Sigma\eta
 &=-iP_-\bigl(\gs(\nu)\ns_\nu\varphi_\eta+\gs(\tau)\ns_\tau\eta\bigr)\\
 &=P_-\ns_\nu\varphi_\eta-P_-\gs(\nu)\gs(\tau)\ns_\tau\eta\\
 &=P_-\ns_\nu\varphi_\eta+P_-\gamma(N)\ns_\tau\eta
  =P_-\ns_\nu\varphi_\eta+\frac{1}{2}\eta.
\end{aligned}
\end{equation}
Modulo a smoothing operator, the map
$\eta\mapsto(\ns_\nu\varphi_\eta)|_{\partial\Sigma}$
is the boundary trace of the covariant normal derivative of the Dirichlet
parametrix. It is therefore pseudodifferential of order one by Taylor's
construction~\cite[Ch.~7, Sec.~12, Theorem~12.6 and Exercises~\mbox{1--2}, pp.~\mbox{55--56}]{TaylorII}.

Let $t$ be the inward normal coordinate and $\omega\ne0$ a tangential
covector. At the boundary, $(\Ds)^2$ has principal symbol
$(|\omega|^2+s^2)\Id$ at $\omega+s\,dt$. This gives the principal
normal equation in each component
\[
 (-\partial_t^2+|\omega|^2)u=0.
\]
The decaying solution with $u(0)=\eta$ is $u(t)=e^{-t|\omega|}\eta$.
Since $\nu=-\partial_t$, \eqref{eq:Dirac-DN-normal} gives
\[
 \sigma_{\mathrm{pr}}(\mathcal T^\Sigma)(\omega)\eta
 =-P_-\partial_t\bigl(e^{-t|\omega|}\eta\bigr)\big|_{t=0}
 =|\omega|\eta,\qquad \eta\in E_-.
\]
Thus $\mathcal T^\Sigma$ is elliptic of order one on $E_-$.

Write $(\cdot,\cdot)_\Sigma$ and $(\cdot,\cdot)_{\partial\Sigma}$ for
the $L^2$ inner products. Let $\chi$ be a smooth spinor with
$P_+\chi=0$ on $\partial\Sigma$. Then $P_-\chi=\chi$ there, so
Green's formula~\eqref{eq:Green} and \eqref{eq:Dirac-Dirichlet} give
\begin{equation}\label{eq:Dirac-DN-energy}
\begin{aligned}
 (\Ds\varphi_\eta,\Ds\chi)_\Sigma
 &=((\Ds)^2\varphi_\eta,\chi)_\Sigma
   -(\gs(\nu)\Ds\varphi_\eta,\chi)_{\partial\Sigma}\\
 &=-(P_-\gs(\nu)\Ds\varphi_\eta,\chi)_{\partial\Sigma}
   =(-iP_-\Ds\varphi_\eta,\chi)_{\partial\Sigma}
   =(\mathcal T^\Sigma\eta,\chi)_{\partial\Sigma}.
\end{aligned}
\end{equation}
Taking $\chi=\varphi_{\eta'}$ and interchanging $\eta,\eta'\in C^\infty(E_-)$,
we obtain
\begin{align*}
 (\mathcal T^\Sigma\eta,\eta')_{\partial\Sigma}
 &= (\Ds\varphi_\eta,\Ds\varphi_{\eta'})_\Sigma
  = \overline{(\Ds\varphi_{\eta'},\Ds\varphi_\eta)_\Sigma}\\
 &= \overline{(\mathcal T^\Sigma\eta',\eta)_{\partial\Sigma}}
  = (\eta,\mathcal T^\Sigma\eta')_{\partial\Sigma}.
\end{align*}
Moreover,
\[
 (\mathcal T^\Sigma\eta,\eta)_{\partial\Sigma}
 =\|\Ds\varphi_\eta\|_\Sigma^2,
\]
which vanishes only for $\eta=0$
by \eqref{eq:MIT-estimate}.

By the preceding identities and ellipticity on the closed manifold
$\partial\Sigma$,
$\mathcal T^\Sigma$ is self-adjoint on $L^2(E_-)$ with domain $H^1(E_-)$
and has compact resolvent \mbox{\cite[Ch.~7, Sec.~10, pp.~34--35]{TaylorII}}.
Its spectrum consists
of positive eigenvalues of finite multiplicity tending to $+\infty$,
and its eigenspinors are smooth.

For a smooth spinor $\varphi$ with trace $\eta\in C^\infty(E_-)$,
the difference $\chi=\varphi-\varphi_\eta$ has zero trace. Thus
$(\Ds\varphi_\eta,\Ds\chi)_\Sigma=0$ by \eqref{eq:Dirac-DN-energy}, and
\[
 \|\Ds\varphi\|_\Sigma^2
 =(\mathcal T^\Sigma\eta,\eta)_{\partial\Sigma}
    +\|\Ds(\varphi-\varphi_\eta)\|_\Sigma^2
 \geq\lambda_1(\mathcal T^\Sigma)\|\eta\|_{\partial\Sigma}^2.
\]
By density (Section~\ref{subsec:MIT}) and continuity of the trace,
this lower bound holds on $\operatorname{Dom}(\Ds_+)$. The extension of a first
eigenspinor attains equality, proving \eqref{eq:intro-Dirac-DN}.

\pagebreak[3]
\begin{samepage}
By \eqref{eq:Dirac-Dirichlet} and \eqref{eq:Dirac-DN}, the eigenvalue
equation $\mathcal T^\Sigma\eta=\lambda\eta$ is equivalent to
\begin{equation}\label{eq:Dirac-Steklov-system}
\begin{aligned}
 &(\Ds)^2\varphi=0
 &\quad&\text{in }\Sigma,\\
 &P_+\varphi=0,\qquad P_-\Ds\varphi=i\lambda\varphi
 &\quad&\text{on }\partial\Sigma,
\end{aligned}
\end{equation}
where $\varphi=\varphi_\eta$. Lemma~\ref{lem:parallel-spinors} gives
a nontrivial solution for $\lambda=1$.
\end{samepage}

\goodbreak
\begin{samepage}
The next lemma is the spinorial analogue of the harmonic
characterization of the first biharmonic Steklov eigenvalue
recalled in Raulot and Savo~\cite[Introduction]{RSFourthOrder}.\par\nobreak
\begin{lemma}[Harmonic variational characterization]
\label{lem:DN-harmonic-characterization}
For every free boundary minimal immersion as in Section~\ref{sec:preliminaries},
\begin{equation}\label{eq:DN-harmonic-quotient}
 \lambda_1(\mathcal T^\Sigma)
 =\min_{\substack{0\ne\psi\in C^\infty(\Sp\Sigma)\\
                    \Ds\psi=0}}
       \frac{\int_{\partial\Sigma}|\psi|^2\ds}
            {2\int_\Sigma|\psi|^2\dd}.
\end{equation}
\end{lemma}

\begin{proof}
For a nonzero smooth harmonic spinor $\psi$, Green's
formula~\eqref{eq:Green} and \eqref{eq:MIT} give
\[
 0=(-i\gs(\nu)\psi,\psi)_{\partial\Sigma}
  =\|P_-\psi\|_{\partial\Sigma}^2-\|P_+\psi\|_{\partial\Sigma}^2,
 \qquad
 \|P_-\psi\|_{\partial\Sigma}^2=\frac{1}{2}\|\psi\|_{\partial\Sigma}^2.
\]
To apply \eqref{eq:intro-Dirac-DN}, we use the bijectivity and regularity
of $\Ds_+$ (Section~\ref{subsec:MIT}) to find a smooth spinor $\varphi$ satisfying
\[
 \Ds\varphi=\psi\quad\text{in }\Sigma,\qquad
 P_+\varphi=0\quad\text{on }\partial\Sigma.
\]
Since $\gs(\nu)\varphi=i\varphi$ on $\partial\Sigma$, Green's
formula~\eqref{eq:Green} and the Cauchy--Schwarz inequality give
\begin{align*}
 \|\psi\|_\Sigma^2
 &=\bigl|(\Ds\varphi,\psi)_\Sigma-(\varphi,\Ds\psi)_\Sigma\bigr|
   =\bigl|(i\varphi,P_-\psi)_{\partial\Sigma}\bigr|\\
 &\leq \|\varphi\|_{\partial\Sigma}\|P_-\psi\|_{\partial\Sigma}
   =\frac{1}{\sqrt{2}}\|\varphi\|_{\partial\Sigma}\|\psi\|_{\partial\Sigma}.
\end{align*}
In particular, $\varphi$ has nonzero trace. Squaring and using
$\Ds\varphi=\psi$ and \eqref{eq:intro-Dirac-DN}, we obtain
\[
 \frac{\|\psi\|_{\partial\Sigma}^2}{2\|\psi\|_\Sigma^2}
 \geq\frac{\|\Ds\varphi\|_\Sigma^2}{\|\varphi\|_{\partial\Sigma}^2}
 \geq\lambda_1(\mathcal T^\Sigma).
\]

Conversely, let $\eta$ be a first eigenspinor with eigenvalue
$\lambda=\lambda_1(\mathcal T^\Sigma)$ and set $\psi=\Ds\varphi_\eta$.
By \eqref{eq:Dirac-Steklov-system}, $\Ds\psi=0$ and $P_-\psi=i\lambda\eta$.
Using \eqref{eq:Dirac-DN-energy} and the boundary identity above, we find
\[
 \|\psi\|_\Sigma^2=\lambda\|\eta\|_{\partial\Sigma}^2>0,\qquad
 \frac{1}{2}\|\psi\|_{\partial\Sigma}^2
 =\|P_-\psi\|_{\partial\Sigma}^2
 =\lambda^2\|\eta\|_{\partial\Sigma}^2.
\]
Hence the quotient in \eqref{eq:DN-harmonic-quotient} attains
its minimum at $\psi$.
\end{proof}
\end{samepage}

\section*{Declarations}

\noindent\textbf{Conflict of interest.} The author declares no conflict of interest.

\smallskip
\noindent\textbf{Generative AI use.} The author used ChatGPT (OpenAI) to correct grammatical errors,
polish the language, improve the writing and readability of the
manuscript, and assist in checking the references and the details
of the proofs. The author takes full responsibility
for its final content.

\smallskip
\noindent\textbf{Data availability.} Data sharing is not applicable to
this article, as no datasets were generated or analyzed during this
study.

\goodbreak
\raggedbottom

\end{document}